\documentclass[twoside,11pt]{article}

\usepackage{amsmath}
\usepackage{amssymb}
\usepackage{latexsym,amsthm}
\usepackage{mathtools}
\usepackage[final]{showkeys}
\usepackage{graphicx}
\usepackage{mathrsfs}
\usepackage{xcolor}
\usepackage{hyperref}
\usepackage{enumitem}
\usepackage{esint}

\newtheorem{lemma}{Lemma}
\newtheorem{corollary}{Corollary}
\newtheorem{theorem}{Theorem}

\newtheorem{proposition}{Proposition}
\theoremstyle{definition}
\newtheorem{remark}{Remark}

\title{
On positivity of the biharmonic equation on 2D annuli \\ with mixed Dirichlet-Navier boundary conditions
}

\author{ 
Marius M\"uller
\thanks{Institut f\"ur Mathematik, Universit\"at Augsburg,
	Universit\"atsstra{\ss}e 2,
	86159 Augsburg, Germany,
E-mail: \texttt{marius1.mueller@uni-a.de}. The author wishes to thank Hans-Christoph Grunau for helpful discussions.
\\ \emph{AI declaration.} AI was not used in the preparation of this manuscript.  
}
}

\date{\today}

\begin{document}

\maketitle

\begin{abstract}
    We study sign changes of solutions to the biharmonic equation on an annulus in $\mathbb{R}^2$, where homogeneous Dirichlet boundary conditions are prescribed in the inner boundary circle and non-homogeneous Navier boundary conditions are prescribed on the outer boundary circle. Because of applications to higher order Alt-Caffarelli-type problems, special interest lies in positivity for perturbations of constant boundary data. Moreover, we focus on the case of small inner radii. 
    We obtain a complete dichotomy result that distinguishes sign-preserving perturbations from sign-changing perturbations. Furthermore, we discuss the size of the region in which this dichotomy holds. 
\end{abstract}

\section{Introduction}
In this article we study sign-changing and sign-preserving properties of the biharmonic \emph{mixed Dirichlet-Navier boundary problem}
\begin{equation} \tag{$BVP(g,\rho)$}
    \begin{cases}
        \Delta^2 w = 0 & \quad \textrm{in $B_1(0) \setminus \overline{B_\rho(0)}$}, \\ w= 0 , \nabla w = 0 & \quad  \textrm{on $\partial B_\rho(0)$}, \\
        w = g, \Delta w = 0 & \quad \textrm{on $\partial B_1(0)$}, 
    \end{cases}
\end{equation}
where $g \in C^5(\partial B_1(0))$ is a nonnegative boundary datum, $\rho \in(0,1)$ and all balls are subsets of $\mathbb{R}^2$. We will put particular focus on small inner radii $\rho \approx 0$. 
Notice that the \emph{pure Navier problem}
\begin{equation*} 
    \begin{cases}
        \Delta^2 w = 0 & \quad \textrm{on $B_1(0) \setminus \overline{B_\rho(0)}$,} \\ w= 0 , \Delta w = 0 & \quad  \textrm{on $\partial B_\rho(0)$,} \\
        w = g, \Delta w = 0 & \quad \textrm{on $\partial B_1(0)$,} 
    \end{cases}
\end{equation*}
can simply be solved by harmonic extension, i.e.\ its solution satisfies $\Delta w \equiv 0$ on $B_1(0) \setminus \overline{B_\rho(0)}$, $w= g$ on $\partial B_1(0)$ and $w= 0$ on $\partial B_\rho(0)$. For this reason, the maximum principle applies and yields that $w \geq 0$ provided that $g \geq 0$. This behavior changes when we consider the \emph{pure Dirichlet problem}  
\begin{equation} 
\label{eq:2}
    \begin{cases}
        \Delta^2 w = 0 & \quad \textrm{on $B_1(0) \setminus \overline{B_\rho(0)}$,} \\ w= 0 , \nabla w = 0 & \quad  \textrm{on $\partial B_\rho(0)$,} \\
        w = g, \nabla w = 0 & \quad \textrm{on $\partial B_1(0)$.} 
    \end{cases}
\end{equation}
Here, sign changes occur and this can be seen as one of the primary examples for the absence of a general maximum principle for fourth order equations. We briefly elaborate on results on sign changes for the pure Dirichlet problem from the literature. A standard technique would be to look at the sign of the \emph{biharmonic Poisson kernel}, cf. \cite{Nicolesco}.  
If our domain were the ball $B_1(0)$ and not the annulus, this Poisson kernel would be positive, cf. \cite[Proposition 5.11]{GGS}. However, this would become false in higher dimensions $n \geq 5$, see e.g.\ \cite[(5.22)]{GGS}. 

At first sight one might be led to think that the limit case $\rho \to 0$ in  \eqref{eq:2} corresponds to the biharmonic Dirichlet problem on $B_1(0)$. This is however not true --- in \cite{NakaiSario} it is shown that in dimension $2$ 
the condition $u(0)=0$ remains relevant in the limit problem. This can be accounted to the continuous Sobolev embedding $H^2(B_1(0)) \hookrightarrow C^0(\overline{B_1(0)})$ in dimensions $2,3$. 
As a result, the limit problem is a different biharmonic problem on the punctured ball. The authors in \cite{NakaiSario} derive that Green's function for the biharmonic operator in the punctured ball under Dirichlet conditions is given by $G_0(x,y) = G(x,y) - 16\pi G(x,0) G(0,y), (x,y \in B_1(0) \setminus \{0 \})$. Here, $G$ is Green's function of the biharmonic operator on $B_1(0)$ with Dirichlet boundary, which is explicitly known by Boggio's formula \cite[p.10]{GGS}. The authors of \cite{NakaiSario} observe that this quantity does make sign changes in small neighborhoods of the origin.
In higher dimensions, \cite[Proposition 2]{GrunauRobert} even shows that domains with small holes can have biharmonic Green's functions with large negative parts.

That Green's function changes sign does not immediately imply that the Poisson kernel changes sign. However, the Poisson kernel on the punctured disk can be computed directly from $G_0$ and it turns out that it also makes sign changes. We provide more details in Appendix \ref{app:Dirichlet}. 

In a nutshell, we have seen that sign changes cannot happen  for the pure Navier problem and that they will happen for the pure Dirichlet problem. For our mixed problem, this raises the following questions. 
\begin{flushleft}
    \textbf{Main Questions.} Do solutions of $(BVP(g,\rho))$ preserve the positivity of $g$ for suitably small $\rho > 0$? If generally not, are there conditions on $g$ that ensure the preservation of positivity?
\end{flushleft}
Literature on the mixed problem is  more sparse than for the pure Dirichlet problem. To the best of the author's knowledge there is not yet a formula for the Poisson kernel on the punctured disk. Somewhat related is the \emph{Steklov problem}, which interpolates between Dirichlet and Navier boundary conditions, cf.  \cite{Mitidieri,GazzolaSweers,PariniThanasis} and references therein, or the monograph \cite[Section 5.4]{GGS}. 

Due to the relevance for applications which we explain later, we are particularly interested in small perturbations of the constant boundary datum $g \equiv 1$. We will see that for $g \equiv 1$ we have a radial solution which does not change sign, cf. Theorem \ref{thm:1}(a). However, since the value $0$ is attained by all solutions of $(BVP(g,\rho))$, even small perturbations could change this behavior.

Notice also that nonnegativity results for small annuli cannot be obtained by studying the limit problem on the punctured disk alone. 
This is simply due to the fact that nonnegativity of a limit does not ensure nonnegativity along the sequence. Such an argument would only be viable if the limit were strictly positive, which is again impossible since each solution of $(BVP(g,\rho))$ must attain $0$ on $\partial B_\rho(0)$. 

The findings of this article can be summarized as follows: Even small perturbations of $g \equiv 1$  destroy positivity if they are not $L^2$-orthogonal to $M:= \mathrm{span}(\{x_1,x_2\})$, whereas perturbations in the direction of $M^\perp$ do preserve the positivity for suitably small $\rho$. Here, $x_1$, $x_2$ are the coordinate functions. As a consequence, we obtain a complete dichotomy result concerning the preservation of positivity for $(BVP(g,\rho))$ in a neighborhood of $g \equiv 1$ for small $\rho$. It would be interesting for future research to understand whether this dichotomy persists when going to higher dimensions and replacing $\mathrm{span}\{x_1,x_2\}$ by the linear span of the first spherical harmonics. Our results quantify explicitly (but possibly not optimally) how small the perturbation size $\lVert g - 1 \rVert_{C^5(\partial B_1(0))}$ can be and how small $\rho$ must be chosen. We now state our main theorems. 
\begin{flushleft}
    \textbf{Main Results}
\end{flushleft}
\begin{theorem}[Existence of sign changing perturbations]\label{thm:1}
\phantom{.}
\begin{itemize}
    \item[$\mathrm{(a)}$] For each $\rho \in (0,1)$ the unique solution of $(BVP(1, \rho))$ does not change sign. 
    \item[$\mathrm{(b)}$]  There exists a family $(g_\varepsilon)_{\varepsilon > 0} \subseteq  C^5(\partial B_1(0))$ such that $ \lim\limits_{\varepsilon  \to 0 } g_\varepsilon = 1$ in $C^5(\partial B_1(0))$ that satisfies: For each $\varepsilon > 0$ small enough there exists  $\rho_\varepsilon \in ( 0, \frac{1}{4})$ such that the unique solution of $(BVP(g_\varepsilon, \rho))$ changes sign for all $\rho \in (0, \rho_\varepsilon)$.  
\end{itemize}
   
\end{theorem}
The family in part (b) of the theorem can acutally be chosen as $g_\varepsilon(x) = 1+ \varepsilon x_1$ for all $x \in \partial B_1(0)$. 

\begin{remark}\label{rem:conjvorbereiten}
  As already announced we can actually show more than Theorem \ref{thm:1}(b), namely the following: For each $g \in C^5(\partial B_1(0))$ that is not orthogonal to $\mathrm{span}(\{x_1,x_2\})$ in $L^2(\partial B_1(0))$, the unique solution of $(BVP(g,\rho))$ must change sign for some suitably small $\rho$.  
\end{remark}
In  $\mathrm{span}(\{x_1,x_2 \})^\perp$ however, the positivity is preserved, as the next theorem shows. To formulate this we need the following notation. To each $g \in C^5(\partial B_1(0))$ we will associate a $2\pi$-periodic function $\tilde{g} : \mathbb{R} \to \mathbb{R}, \theta \mapsto g(\cos(\theta), \sin(\theta))$. Note that $\tilde{g} \in C^5(\mathbb{R})$ and its derivatives will be denoted by $\tilde{g}^{(k)}$, $k = 1,...,5$.   

\begin{theorem}[Preservation of positivity in all remaining directions] \label{thm:1b}
Let $$X := \left\lbrace g \in C^5(\partial B_1(0)) : g \perp \mathrm{span}\{x_1,x_2\} \; \textrm{in $L^2(\partial B_1(0))$} \right\rbrace.$$
Then for each nonnegative  $g \in X \setminus \{0 \}$ such that $\frac{\lVert \tilde{g}^{(3)} \rVert_{L^2(-\pi,\pi)}}{\int_{\partial B_1} g}  < \frac{\sqrt{3}}{8\pi^2}$ 
 there exists $\rho_g > 0$ such that for all $\rho \in (0, \rho_g)$ the unique solution of $(BVP(g, \rho))$ does not change sign. 
\end{theorem}

The quantity $\rho_g$ can be chosen uniformly in terms of $\frac{\lVert g \rVert_{C^5(\partial B_1(0))}}{\int_{\partial B_1} g}$, i.e.\ there exists an increasing and continuous function $L: \mathbb{R} \to (0,\infty)$ such that $\frac{1}{\rho_g} \leq L (\frac{\lVert g \rVert_{C^5(\partial B_1(0))}}{\int_{\partial B_1} g} )$. The proof will deliver an explicit expression for $L$. 

 The smallness assumption $\frac{ \lVert \tilde{g}^{(3)} \rVert_{L^2(-\pi,\pi)}}{\int_{\partial B_1} g} < \frac{\sqrt{3}}{8\pi^2}$ is for example satisfied in a small neighborhood of $g \equiv 1$ and hence the family  in Theorem \ref{thm:1}(b) cannot consist of elements of $X$ (at least not for suitably small $\varepsilon > 0$). 
 We have to leave the question open whether the smallness assumption can be removed.
 To challenge this assumption, we look explicitly into nonnegative quadratic polynomials in $X$, i.e.\ the case where $g  \in    \mathrm{span}(\{ 1, x_1^2, x_1x_2, x_2^2 \})$, and find that there are no sign changes for suitably small radii without any smallness assumption. 
 
Next, we will briefly elaborate on the proof techniques. Theorem \ref{thm:1} is based on an explicit formula for the biharmonic Poisson kernel for the limit  problem on the punctured disk, which we obtain with Fourier analysis techniques. The first step towards the proof of Theorem \ref{thm:1b} is the observation that this Poisson kernel is nonnegative under our smallness assumption. However, because the value $0$ is attained by this Poisson kernel (naturally, due to persistence of the condition $u(0) = 0$ in the limit $\rho \to 0$ as observed by \cite{NakaiSario}) this does not immediately yield nonnegativity of the problem in annuli. To tackle this issue, we examine the convexity of solutions of $(BVP(g, \rho))$ for suitably small values of $|x|$. Convexity is a helpful property as critical points of a convex function are already global minima. Notice that for each $\rho > 0$ we must have critical points on $\partial B_\rho(0)$ that attain the value $0$, due to Dirichlet boundary conditions in the inner sphere. Having excluded sign changes for small values of $|x| \approx \rho$ by convexity, we turn to non-small values of $|x|$. To discuss these, we derive strict positivity of the biharmonic Poisson kernel for our limit problem on the punctured disk under our smallness assumption. 
 \begin{flushleft}
     \textbf{Applications}
 \end{flushleft}
 
Mixed boundary problems as in $(BVP(g,\rho))$ are of interest because they occur as solutions of biharmonic Alt-Caffarelli problems, which have recently raised a lot of interest, see \cite{GMMathAnn,GM2,MuellerAMPA,MuellerAnisotropic,MuellerElasticGraphs,Nahon1,Nahon2,DKV20,DKV19,Miura1,Miura2,MuellerPolyharmonic} and references therein. Studying sign changes is therefore relevant from the modeling point of view, since applications of Alt-Caffarelli functionals to e.g.\ \emph{gecko adhesion} \cite{PerssonGorb} are most meaningful when there are no sign changes (which means that we have adhesion to and not penetration of the zero level). In parts of \cite{Miura1,Miura2,DKV20} the authors even add an obstacle constraint to the Alt-Caffarelli problem to ensure nonnegativity of minimizers. Hence, our study provides insights under which conditions this additional obstacle constraint is needed.
\begin{flushleft}
    \textbf{Structure of the article}
\end{flushleft}

The article is organized as follows. After recalling some notation for biharmonic functions as well as existence theory and weak formulations in Section \ref{sec:prelim} we give explicit Fourier expansions of solutions of $(BVP(g,\rho))$ in Section \ref{sec:3}. In Section \ref{sec:4} we study the limit case $\rho \to 0$ and derive a formula for the mixed Poisson kernel on the punctured disk. We also discuss how this implies Theorem \ref{thm:1}. In Section \ref{sec:6} we prove Theorem \ref{thm:1b} and discuss the smallness assumptions. The article is complemented by an appendix where the Poisson kernel of the biharmonic Dirichlet problem on the punctured disk is studied. 
 
\section{Preliminaries}\label{sec:prelim}
 In the following, we shall denote for $r_2> r_1 > 0$  the annulus  $A_{r_1,r_2} := B_{r_2}(0) \setminus \overline{B_{r_1}(0)}$, and (if not stated otherwise) $B_r := B_r(0)$. For a set $A \subset \mathbb{R}^2$ we denote by $\chi_A$ the characteristic function of $A$. The set of matrices $A \in \mathbb{R}^{2\times 2}$ is always endowed with the Hilbert-Schmidt norm $|A| := \sqrt{\sum\limits_{i,j= 1}^2 a_{ij}^2}.$ Moreover, we define for any measure $\mu$ and any measurable set $E$ such that $\mu(E) > 0$ the \emph{average integral} $$\fint_E f \; \mathrm{d}\mu := \frac{1}{\mu(E)} \int_E f \; \mathrm{d}\mu.$$
For the sake of simplicity of notation, we leave out $\mathrm{d}\mu$ if $\mu= \mathcal{H}^1$ is the one-dimensional Hausdorff measure. 
Suppose that $v \in H^2(A_{\rho,1})$ is such that $v\vert_{\partial B_\rho}(0), \nabla v\vert_{\partial B_\rho(0)} =0$ in the sense of Sobolev traces. We can define the \emph{extension} $E v \in H^2(B_1(0))$ through $Ev(x) :=\begin{cases}
    v(x) & |x| \in A_{\rho,1}  \\ 0 & |x| \leq \rho
\end{cases}$. One is readily convinced that this extension lies indeed in $H^2(B_1(0))$ since the Sobolev traces of the functions and the first derivatives coincide on $\partial B_\rho(0)$ in both cases. 

\subsection{Existence Theory and basic estimates}

\begin{lemma}[cf. \cite{GMMathAnn}] \label{lem:existence}
    Let $g \in C^5(\partial B_1(0))$. Then for each $\rho > 0$ $(BVP(g, \rho))$ possesses a unique solution in $w_\rho \in C^\infty(A_{1,\rho}) \cap C^{4,\alpha}(\overline{A_{1,\rho}})$ for any $\alpha < 1$. Furthermore, the extension $Ew_\rho $ is the unique minimizer of  
    \begin{equation*}
        \mathcal{E}(u) := \int_{B_1(0)} (\Delta u)^2 \, \mathrm{d}x \qquad \textrm{among all $u \in H^2(B_1(0)): u\vert_{\partial B_1(0)} = g, u\vert_{B_\rho(0)} \equiv 0 $.}
    \end{equation*} 
\end{lemma}
\begin{proof}
   Existence and minimality properties are discussed in \cite[Lemma 2]{GMMathAnn}. Concerning the regularity, we refer to \cite[Theorem 2.19]{GGS}.
\end{proof}

\begin{remark}\label{eq:rem2}
    The previous result implies that a weak formulation of $(BVP(g, \rho))$ can be given as follows. We look for $w \in H^2(B_1(0))$ such that $w\vert_{\partial B_1(0)} = g, w\vert_{B_\rho(0)} \equiv 0$ and 
    \begin{equation*}
        \int_{B_1(0)} \Delta w \Delta \varphi = 0 \quad \textrm{for all $\varphi \in H^2(B_1(0)): \varphi\vert_{\partial B_1(0)} = 0, \varphi\vert_{B_\rho(0)} \equiv 0 $.}
    \end{equation*}
    These conditions are equivalent to $w$ being (the extension of) a classical solution of $(BVP(g, \rho))$, which is easily seen by deducing strict convexity of $\mathcal{E}$ and hence uniqueness of its minimizer. In particular, the weak solution defined this way is unique.
\end{remark}

\begin{remark}\label{eq:remtre}
    Let $g \in C^5(\partial B_1(0)), g\not\equiv 0$ and $w_\rho$ be the unique solution of $(BVP(g,\rho))$. Despite the fact that $w_\rho \in C^{4,\alpha}(\overline{A_{1,\rho}})$, the extension $Ew_\rho$ is less regular. Indeed, $Ew_\rho \not \in C^2(\overline{B_1(0)})$. We shall give a proof of this fact. Assume for a contradiction that $E w_\rho \in C^2(\overline{B_1(0)})$. Note that by our boundary conditions $\Delta (E w_\rho) =0$ in $ B_\rho(0)$ and $\Delta (E w_\rho) =0$ on $\partial B_1(0)$. The continuity of $\Delta (E w_\rho)$ shows that it must also vanish on $\overline{B_\rho(0)}$. This implies that $\Delta (E w_\rho)$ is a harmonic function in $C^0(\overline{A_{1,\rho}})$ that vanishes on $\partial A_{\rho,1} = \partial B_1(0) \cup \partial B_\rho(0)$. The classical maximum principle yields $\Delta (E w_\rho) \equiv 0$ on $A_{\rho,1}$. We infer that $\Delta (E w_\rho) =0$ on $B_1(0)$. Due to the fact that $Ew_\rho \equiv 0$ in $B_\rho(0)$ this implies by unique continuation that $Ew_\rho \equiv 0$. However, this implies $g \equiv 0$, which we excluded. A contradiction.  
\end{remark}

Next, we derive a $H^2$-estimate for solutions of $(BVP(g,\rho))$ that is uniform in $\rho$.

\begin{lemma}\label{lem:2A}
    Let $u$ be the unique solution of $(BVP(g,\rho))$ and let $\delta > 0$. Then there exists a constant $C_\delta> 0$  such that for all $\rho \in (0, 1-\delta)$ we have
  $      \lVert u \rVert_{H^2(A_{\rho,1})}  \leq C_\delta  \lVert g \rVert_{C^{3}(\partial B_1(0))}.$
\end{lemma}
\begin{proof}
Note that $\lVert u \rVert_{H^2(A_{\rho,1})} = \lVert Eu \Vert_{H^2(B_1(0))}$. In addition, let $h_g \in C^{4,\alpha}(\overline{B_1(0)})$ be the harmonic extension of $g$ on $\overline{B_1(0)}$. In particular, $Eu- h_g \in H^2(B_1(0)) \cap H_0^1(B_1(0))$. As a result of \cite[Corollary 2.29]{GGS} we obtain a constant $C> 0$ independent of $\rho$ such that
\begin{equation*}
    \lVert Eu - h_g \rVert_{H^2(B_1(0))} \leq C \lVert \Delta (Eu - h_g) \rVert_{L^2(B_1(0))} = C \sqrt{\int_{B_1(0)} (\Delta u)^2 \; \mathrm{d}x.}
\end{equation*}
Now choose some $v \in C^\infty(B_1(0))$ such that $v \vert_{\partial B_1(0)} = 1$ and $v \vert_{ B_\rho(0) } = 0$ and such that $0 \leq v \leq 1, |\nabla v| \leq \frac{2}{1-\rho} \leq \frac{2}{\delta}, |D^2v | \leq \frac{2}{(1-\rho)^2} \leq \frac{2}{\delta^2}$. Due to the minimality statement for $u$ in Lemma \ref{lem:existence} we may estimate
\begin{equation*}
    \int_{B_1(0)} (\Delta u)^2 \; \mathrm{d}x = \mathcal{E}(u) \leq \mathcal{E}(v\cdot h_g) \leq 4 \sqrt{\pi} \lVert v \rVert_{C^2}  \lVert h_g \rVert_{C^2} \leq C_\delta \lVert g \rVert_{C^3(\partial B_1(0))},
\end{equation*}
where we used elliptic regularity and $C^3(\partial B_1(0)) \hookrightarrow C^{2,\alpha}(\partial B_1(0)) \hookrightarrow C^2(\partial B_1(0))$ in the last step. Note that $C_\delta \leq \frac{C}{\delta^2}$ as the choice of $v$ suggests. 
We may now calculate
\begin{align*}
    \lVert u \rVert_{H^2(A_{1,\rho})} & = \lVert Eu \rVert_{H^2(B_1(0))}    = \lVert Eu - h_g + h_g \rVert_{H^2(B_1(0))} \leq \lVert Eu - h_g \rVert_{H^2(B_1(0))} + \lVert h_g \rVert_{H^2(B_1(0))}
     \\& \leq C_\delta \lVert g \rVert_{C^3(\partial B_1(0))} + C\lVert g \rVert_{C^3(\partial B_1(0))},
\end{align*}
again using elliptic regularity in the last step. The claim follows. 
\end{proof}

\subsection{Harmonic and biharmonic functions}
Recall that the Laplacian in polar coordinates is given by $\Delta = \partial^2_{rr}+ \frac{1}{r} \partial_r + \frac{1}{r^2} \partial^2_{\theta \theta}$. From this formula, one can directly infer the following two classical lemmas whose proof is safely omitted.
\begin{lemma}\label{eq:radialbiharmonic}
    Let $\rho \in (0,1)$ and $u: A_{\rho,1} \to \mathbb{R}$ be a biharmonic and radial function. Then there exist $c_1,c_2,c_3,c_4 \in \mathbb{R}$ such that $
        u(x) = c_1 |x|^2 \log|x| +
         c_2 \log|x| + c_3 |x|^2 + c_4.
    $
\end{lemma}

\begin{lemma} Let $k, m \in \mathbb{Z}$. Then $\Delta (r^k \cos(m\theta))  = (k^2- m^2)r^{k-2} \cos(m \theta)$.
\end{lemma}
Now, let $g \in C^5(\partial B_1(0))$. Recall that we may define the  $2\pi$-periodic function $\tilde{g}: \mathbb{R} \to \mathbb{R}, \theta \mapsto g(\cos \theta, \sin \theta)$ which lies in $C^5(\mathbb{R})$. 
 We may thus associate a Fourier expansion
\begin{equation}\label{eq:20C}    \tilde{g}(\theta) = \left( \fint_{\partial B_1} g \right) + \sum_{k = 1}^\infty a_k \cos(k \theta) + b_k \sin(k\theta), 
\end{equation}
where
\begin{equation*}
    a_k := \frac{1}{\pi} \int_{-\pi}^{\pi} \tilde{g}(\theta) \cos(k \theta) \; \mathrm{d}\theta , \qquad b_k := \frac{1}{\pi}  \int_{-\pi}^{\pi} \tilde{g}(\theta) \sin(k \theta)  \; \mathrm{d}\theta
. \end{equation*}
The series in \eqref{eq:20C} converges absolutely in $C^3([-\pi,\pi])$ to $\tilde{g}$ and due to the smoothness and $L^2$-orthogonality of the elementary trigonometric functions we also have for each $\ell \in \{1,...,5\}$
\begin{equation}\label{eq:sumsofFouriercoeff}
 \sum_{k = 1}^\infty  k^{2\ell} (a_k^2+ b_k^2)  \leq   \lVert \tilde{g}^{(\ell)} \rVert_{L^2(-\pi,\pi)}^2 < \infty.
\end{equation}
The \emph{harmonic extension} $h_g \in C^{4,\alpha}(\overline{B_1(0)})$ of $g$ to $\overline{B_1(0)}$ can explicitly be given by

\begin{equation*}
    h_g(x) = \fint_{\partial B_1} g + \sum_{k = 1}^\infty a_k r^k \cos(k\theta) + b_k r^k \sin (k \theta), \quad \textrm{where }x =(r \cos \theta, \sin \theta)^T. 
\end{equation*}
The above series converges in $C^4(\overline{B_1(0)})$ due to \eqref{eq:sumsofFouriercoeff}.
Next, we give an explicit estimate for $\lVert D^2 h_g \rVert_{L^\infty(B_1(0))}$, which will be of use later.
\begin{lemma}\label{lem:5C}
    Let $g \in C^5(\partial B_1(0))$ and $h_g$ be as above. Then 
   $
        \lVert D^2 h_g \rVert_{L^\infty(B_1(0))} \leq \frac{2\pi}{\sqrt{3}} \lVert \tilde g^{(3)} \rVert_{L^2(-\pi,\pi)}.
$
\end{lemma}
\begin{proof}
    Rewrite $r^k \cos(k \theta) = \mathrm{Re}(x_1+ i x_2)^k$ and $r^k \sin(k \theta) = \mathrm{Im}(x_1+ i x_2)^k$ and compute that  for $k = 1$ the second derivatives of these functions vanish and for  
    $k \geq 2$  we have
    $\partial^2_{x_\ell x_m } \mathrm{Re}(x_1+i x_2)^k = k (k-1) \mathrm{Re}(i^{\ell+m-2} (x_1+ i x_2)^{k-2})$. Therefore, the Hilbert-Schmidt norms of the Hesse matrices can be bounded by $2 k^2 |x|^{k-2} \leq 2k^2$ for each $k \geq 2$. We infer that 
    \begin{equation*}
        \lVert D^2 h_g \rVert_{L^\infty(B_1(0))} \leq \sum_{k = 2}^\infty 2k^2 (|a_k| + |b_k|). 
    \end{equation*}
    Now we may estimate with the Cauchy-Schwarz inequality 
    \begin{equation}\label{eq:2k^2}
     \sum_{k = 2}^\infty 2k^2 (|a_k| + |b_k|)  \leq   2 \sum_{k = 1}^\infty \frac{1}{k} k^3 (|a_k| + |b_k|)  \leq 2 \sqrt{\sum_{k = 1}^\infty \frac{1}{k^2} } \sqrt{\sum_{k = 1}^\infty k^6 (|a_k| + |b_k|)^2 }. 
    \end{equation}
   Using $\sum\limits_{k = 1}^\infty \frac{1}{k^2} = \frac{\pi^2}{6}$ and $(|a_k| + |b_k|)^2 \leq 2(|a_k|^2 + |b_k|^2)$ we obtain 
    \begin{equation*}
        \lVert D^2 h_g \rVert_{L^\infty} \leq \frac{2\pi}{\sqrt{3}} \sqrt{\sum_{k= 1}^\infty k^6 (|a_k|^2 + |b_k|^2) } \leq \frac{2\pi}{\sqrt{3}} \lVert \tilde{g}^{(3)} \rVert_{L^2(-\pi,\pi)}.
    \end{equation*}
    The desired estimate follows. 
\end{proof}

\section{The Fourier Ansatz}\label{sec:3}

As a consequence of \eqref{eq:20C}, it is sufficient  to look at $(BVP(g,\rho))$ for $g\equiv  1$, $g \equiv   \cos(k (\cdot) ) $ and $g \equiv \sin(k(\cdot)), (k \in \mathbb{N})$. Here, (with slight abuse of notation) $ g \equiv \cos(k(\cdot))$ means that $g \in C^5(\partial B_1(0))$ is such that $\tilde g(\theta)= \cos(k\theta)$ (and analogously for $\sin(k(\cdot))$). In the following, we will compute explicit solution formulas for these boundary data. 

\begin{lemma}\label{lem:wrho0}
    The unique solution $w_{0,\rho}: A_{\rho,1} \to \mathbb{R}$ of $(BVP(1,\rho))$ is given by 
$$
      w_{0,\rho}(x) =1 -  \frac{|x|^2 \log|x| + 1 - |x|^2 -(2\rho^2 \log \rho - \rho^2) \log|x|}{1- \rho^2 + 2 \rho^2 \log \rho - 2 \rho^2 \log^2 \rho} . 
    $$
\end{lemma}
\begin{proof}
    By uniqueness (Remark \ref{eq:rem2}) it is evident that $w_{0,\rho}$ must be radial. Now, with $r= |x|$ we obtain $c_1,c_2,c_3,c_4 \in \mathbb{R}$ such that $w := w_{\rho, 0}$ satisfies 
   $
        w(x) = c_1 r^2 \log r + c_2 \log r + c_3 r^2 + c_4. 
   $
    An easy calculation yields $\Delta (r^2 \log r) = 4 + 4 \log r $ and hence 
    $
        \Delta w (x) = 4 c_1 ( 1+ \log(r)) + 4c_3.
  $
    Looking at $|x|= 1$ we conclude from the boundary condition $\Delta w\vert_{\partial B_1(0)} = 0$ that $4c_1 + 4 c_3 = 0$, i.e.\ $c_3 = - c_1$. Moreover, $w\vert_{\partial B_1(0)} = 1$ yields $c_3 + c_4 = 1,$ i.e.\ $c_4 =1 - c_3=1+ c_1.$ This yields $w(x) = c_1 r^2 \log r- c_1 r^2 + c_1 + c_2 \log r +1$. Now, forming $\partial_r w(x) = \nabla w(x) \cdot \frac{x}{|x|}$ we obtain
    \begin{equation*}
        \partial_r w (x) = c_1 [2r \log r + r] - 2 c_1 r + \frac{c_2}{r}  = c_1 [2r \log r -r] + \frac{c_2}{r}.
    \end{equation*}
    Looking at the case $|x|= \rho$ we obtain $c_2 = - c_1 (2 \rho^2 \log \rho - \rho^2)$.
    We conclude
    \begin{equation*}
        w(x)= c_1 [ r^2 \log r - r^2 + 1 - (2\rho^2 \log \rho - \rho^2) \log r] +1.
    \end{equation*}
    Using $w (x) \vert_{|x|= \rho } = 0$ we obtain $c_1 = -\frac{1}{1-\rho^2 + 2\rho^2 \log \rho - 2 \rho^2 \log^2 \rho}$.
    The claim follows.
\end{proof}

The following lemma gives some estimates for $w_{0,\rho}$ that will be useful later. 

\begin{lemma}\label{lem:6} Let $w_{0,\rho}$ be as above and define $c(\rho) := 1- \rho^2 + 2 \rho^2 \log \rho - 2 \rho^2 \log^2 \rho$. Then for each $y \in \partial B_1(0)$ the function $f: [\rho, 1] \to \mathbb{R}, f(t) :=  c(\rho) w_{0,\rho}(ty) $ satisfies  $ f''(t) \geq -2 \log t - 1$ for all $t\in [\rho,1]$. 
\end{lemma}
\begin{proof}
  Using that 
    $
        c(\rho) w_{0,\rho}(ty) = c(\rho) - t^2 \log t - 1 +t^2 - ( \rho^2 - 2 \rho^2 \log \rho) \log t
   $
    we calculate
    \begin{align*}
        f'(t) & = t-2t \log t - \frac{1}{t}(\rho^2- 2 \rho^2 \log \rho),  \\
        f''(t)  & = -2 \log t - 1 + \frac{1}{t^2} ( \rho^2- 2\rho^2 \log \rho) . 
    \end{align*}
    Since $\rho^2 - 2 \rho^2 \log \rho \geq 0 $ we may estimate independently of $\rho$ that $f''(t) \geq -2\log t - 1$.
\end{proof}

\begin{lemma}\label{lem:ukshovksho}
    The unique solution $u_{k,\rho}$ of $(BVP(\rho, \cos(k\cdot)))$ satisfies
    \begin{equation}\label{eq:15A} 
        \Delta u_{k,\rho}(r \cos \theta, r \sin \theta) = d_{k,\rho} (r^{-k}- r^{k}) \cos(k\theta), \quad \textrm{where} \quad   d_{k,\rho} = \frac{2k}{ \int_{\rho}^1 r(r^k-r^{-k})^2 \; \mathrm{d}r}.
    \end{equation}
     In particular, 
    \begin{equation}\label{eq:17}
        \lVert \Delta u_{k,\rho} \rVert_{L^2(A_{\rho,1})}^2 = 2k \pi d_{k , \rho}. 
    \end{equation}
    The same estimates hold for the unique solution $v_{k,\rho}$ of $(BVP(\rho, \sin(k\cdot)))$ 
\end{lemma}
\begin{proof}
    Our ansatz for $u= u_{k ,\rho}$ is of the form $u(x) = f(r) \cos(k \theta)$ for $x= (r \cos \theta, r \sin \theta)^T$ .  Here $f\in C^{4,\alpha}([\rho,1])$ and $f(\rho)= f'(\rho)= 1,f(1)=0$. Defining $g(r)= f''(r) + \frac{1}{r} f'(r) - \frac{k^2}{r^2} f(r)$ we obtain $\Delta u(x) = g(r) \cos(k \theta)$. Since $\Delta u$ is harmonic on $A_{\rho,1}$ we obtain $g''(r) + \frac{1}{r}g'(r) - \frac{k^2}{r^2} g(r) = 0$ and hence there exist $c_1,c_2 \in \mathbb{R}$ such that $g(r) = c_1 r^k + c_2 r^{-k}$. Hence, we infer for $x= (r \cos \theta, r \sin \theta)^T$ 
    \begin{equation*}
        \Delta u(x) = (c_1 r^k + c_2 r^{-k}) \cos(k\theta)
.    \end{equation*}
    Using that $\Delta u(x)\vert_{|x|= 1} = 0$ we obtain $c_1 +c_2 = 0$ and thus 
    \begin{equation}\label{eq:19A}
        \Delta u(x) = c_1( r^{k}- r^{-k}) \cos(k \theta) .
    \end{equation}
    Our next goal is to calculate $c_1$. To this end, we calculate with integrations by parts (with $\nu$ denoting the outward pointing unit normal)
\begin{align*}
       & \int_{A_{\rho,1}} (\Delta u)^2  \; \mathrm{d}x   = \int_{\partial B_1} \Delta u \partial_\nu u  \; \mathrm{d}\mathcal{H}^1 - \int_{\partial B_\rho} \Delta u \partial_\nu u  \; \mathrm{d}\mathcal{H}^1 - \int_{A_{\rho,1}} \nabla u \cdot \nabla (\Delta u ) \, \mathrm{d}x 
        \\ & = - \int_{A_{\rho,1}} \nabla u \cdot \nabla (\Delta u ) \, \mathrm{d}x 
        = - \int_{\partial B_1} u \partial_\nu \Delta u \, \mathrm{d}\mathcal{H}^1 + \int_{\partial B_\rho} u \partial_\nu \Delta u \, \mathrm{d}\mathcal{H}^1  = - \int_{\partial B_1} u \partial_\nu \Delta u \, \mathrm{d}\mathcal{H}^1.
    \end{align*}
    Using \eqref{eq:19A} on $\partial B_1$ we obtain for $x=(\cos \theta, \sin \theta)^T$ that $\partial_\nu \Delta u(x) = 2k c_1 \cos(k\theta) $. This 
    and $u(\cos \theta, \sin \theta)= \cos(k \theta)$ yields
    \begin{equation*}
        \int_{A_{\rho,1}} ( \Delta u)^2 \; \mathrm{d}x = - 2k c_1 \int_{-\pi}^{\pi} \cos(k\theta)^2 \;\mathrm{d}\theta = -2k \pi c_1.
    \end{equation*}
    As a result, we find $c_1 = -\frac{1}{2k \pi}  \int_{A_{\rho,1}} ( \Delta u)^2 \; \mathrm{d}x$. Using this in \eqref{eq:19A} yields for $x= (r\cos \theta, r \sin \theta)^T$
    \begin{equation}\label{eq:23A}
        \Delta u (x) = -\frac{1}{2k \pi}  \left[\int_{A_{\rho,1}} (\Delta u )^2 \, \mathrm{d}y \right]  (r^k - r^{-k})\ \cos(k\theta) .
    \end{equation}
    Squaring this expression and integrating over $A_{\rho,1}$ (in polar coordinates), we find 
    \begin{align*}
       \int_{A_{\rho,1}} (\Delta u)^2  \, \mathrm{d}x  & = \frac{1}{4k^2\pi^2} \left[\int_{A_{\rho,1}} (\Delta u )^2 \, \mathrm{d}y \right] ^2 \int_{\rho}^1 \int_0^{2\pi}  (r^k - r^{-k})^2 \cos^2(k \theta) r\; \mathrm{d}\theta \;  \mathrm{d}r
       \\ & = \frac{1}{4k^2\pi} \left[\int_{A_{\rho,1}} (\Delta u )^2 \, \mathrm{d}y \right] ^2 \int_{\rho}^1 r(r^k-r^{-k})^2 \; \mathrm{d}r .
    \end{align*}
    As a result, we infer 
    \begin{equation*}
        \int_{A_{\rho,1}} ( \Delta u)^2 \, \mathrm{d}x = \frac{4k^2 \pi}{\int_{\rho}^1 r(r^k-r^{-k})^2 \; \mathrm{d}r}.
     \end{equation*}
     Defining now $d_{k,\rho}$ as in \eqref{eq:15A} yields 
     \eqref{eq:17}.
     Plugging this into \eqref{eq:23A} implies \eqref{eq:15A}. 
\end{proof}

For later use, we will need a bound for $d_{k,\rho}$  for small $\rho$, which we will show in the subsequent lemma.

\begin{lemma}\label{lem:dkrhoestimate}
   Let $k \geq 2$ and $\rho \in (0,\frac{1}{4})$. Define $d_{k ,\rho}$ as in \eqref{eq:15A}. Then 
    $
        d_{k ,\rho} \leq \frac{16}{3}k^2 \rho^{2k-2}.
    $
\end{lemma}
\begin{proof}
    We first compute using that $\rho \in (0,1)$
    \begin{align*}
        \int_{\rho}^1 r ( r^k - r^{-k})^2 \; \mathrm{d}r  & = \int_\rho^1 r ( r^{2k} - 2 + r^{-2k}) \; \mathrm{d}r \geq \int_\rho^1 (-2r + r^{-2k+1}) \; \mathrm{d}r  \\ & \geq -2 + \int_\rho^1 r^{-2k+1} \; \mathrm{d}r  \geq -2 + \frac{1}{2k-2} \rho^{2-2k} = \frac{\rho^{2-2k}}{2k-2} ( 1 -  (4k-4) \rho^{2k-2}). 
        \end{align*}
       Now, using $\rho \leq \frac{1}{4}$, we may estimate the term in parentheses from below by $1- \frac{4k-4}{4^{2k-2}} = 1 - 64\frac{(k-1)}{16^k}$. An easy induction shows that for $k \geq 2$ we have $\frac{k-1}{16^k} \leq \frac{2-1}{16^2} =\frac{1}{256}$. Using this, we may estimate the term in the parentheses from below by $\frac{3}{4}$ and thus we have for $\rho\in (0,\frac{1}{4})$
        \begin{equation*}
            \int_{\rho}^1 r ( r^k - r^{-k})^2 \; \mathrm{d}r \geq \frac{3}{4} \frac{\rho^{2-2k}}{2k-2}.
        \end{equation*}
        Using this in the definition of $d_{k,\rho}$ in $\eqref{eq:15A}$ we infer 
       $
            d_{k ,\rho} \leq \frac{2k}{\frac{3}{4} \frac{\rho^{2-2k}}{2k-2}} = \frac{4}{3} (2k)(2k-2) \rho^{2k-2}. 
        $
        The claim follows from the estimate $2k-2 \leq 2k$. 
\end{proof}

\begin{remark}\label{remd1rhogegen0}
    For $k = 1$ and $\rho \in (0, \frac{1}{4})$ we can also provide an  estimate that shows $d_{1,\rho} \to 0 $ as $\rho \to 0$.  To this end we estimate first 
    \begin{equation*}
        \int_\rho^1 r (r-r^{-1})^2 \; \mathrm{d}r =  \int_\rho^1 \frac{1}{r} (r^2-1)^2 \; \mathrm{d}r  \geq \int_\rho^{\frac{1}{2}} \frac{1}{r} (r^2-1)^2 \; \mathrm{d}r  \geq \frac{9}{16} \int_{\rho}^{\frac{1}{2}} \frac{1}{r} \; \mathrm{d}r = \frac{9}{16}(-\log(2) - \log(\rho)).
    \end{equation*}
    Hence, the definition of $d_{1,\rho}$ in \eqref{eq:15A} yields 
    $
        d_{1,\rho} \leq  \frac{32}{9(-\log(2\rho))}.
$
\end{remark}

The rest of this section is dedicated to $W^{2,\infty}$-estimates for $u_{k,\rho},v_{k,\rho}$ which are uniform in $\rho$. These will become relevant for the convexity discussion. 

\begin{lemma}\label{lem:7} Suppose that $k \geq 2$ and $\rho \in (0, \frac{1}{2})$. 
    Let $u_{k,\rho}, v_{k,\rho}$ be as in Lemma \ref{lem:ukshovksho} and let $h_k, \tilde{h}_k$ be the harmonic extensions of $\cos(k\cdot)$, $\sin(k\cdot)$ respectively. Then 
  $$
        \lVert D^2 (u_{k,\rho}- h_k) \rVert_{L^\infty(A_{\rho,1})} \leq  23k^2 (\rho^{-k} d_{k,\rho} + \rho^{k-2}) . 
    $$
    The same estimate holds for $\lVert D^2 (v_{k,\rho}- \tilde{h}_k) \rVert_{L^\infty(A_{\rho,1})}$.
\end{lemma}
\begin{proof} 
  Let $u = u_{k ,\rho}$. We know from Lemma \ref{lem:ukshovksho} that for $x = (r \cos \theta , r \sin \theta)^T$ we have $u(x) = f(r) \cos(k \theta)$, where $f\in C^{4,\alpha}([\rho ,1])$, $f(\rho)= f'(\rho)= 0, f(1) = 1$ and $f$ solves the differential equation
  $f''(r) + \frac{1}{r}f'(r) - \frac{k^2}{r^2} f(r) = d_{k,\rho} (r^{-k} - r^k)$. Note that the same differential equation is solved (not necessarily with the correct boundary data) by 
  \begin{equation*}
      \tilde{f}(r) = \frac{d_{k,\rho}}{4-4k} r^{2-k} - \frac{d_{k,\rho}}{4+4k} r^{2+k}. 
  \end{equation*}
   Since $\tilde{f}$ has in general not the desired boundary data, we must add a homogenous solution, i.e.\ there exist $c_1,c_2 \in \mathbb{R}$ such that
  \begin{equation*}
      f(r) = \frac{d_{k,\rho}}{4-4k} r^{2-k} - \frac{d_{k,\rho}}{4+4k} r^{2+k}  + c_1 r^k + c_2 r^{-k}.
  \end{equation*}
  Using that $(r \cos \theta , r \sin \theta) \mapsto (c_1 r^k + c_2 r^{-k}) \cos(k \theta)$ defines a harmonic function on $A_{\rho,1}$ this yields for $x= (r \cos \theta, r \sin \theta)^T$
  \begin{equation}\label{eq:30A}
      u_{\rho,k} (x) = \frac{d_{k,\rho}}{4-4k} r^{2-k} \cos(k\theta) - \frac{d_{k,\rho}}{4+4k} r^{2+k} \cos(k \theta) + h(x),
  \end{equation}
  where $h$ is harmonic on $A_{\rho,1}$. From the fact that $u_{\rho,k}\vert_{\partial B_1(0)} = \cos(k(\cdot))$ and $u_{\rho,k}\vert_{\partial B_\rho(0)} = 0$  we may read off the boundary values for $h$, namely
  \begin{equation*}
      h(\cos \theta, \sin \theta) = (1- \tfrac{d_{k,\rho}}{4-4k} + \tfrac{d_{k,\rho}}{4+4k}) \cos(k \theta) , \quad  h(\rho\cos \theta,  \rho\sin \theta) = ( \tfrac{d_{k,\rho}}{4+4k} \rho^{2+k} - \tfrac{d_{k,\rho}}{4-4k} \rho^{2-k} )  \cos(k \theta)
  .\end{equation*}
  Now notice that the harmonic  extension $h_k$ of $\cos(k\cdot)$ to $\overline{B_1(0)}$ is uniquely determined by $h_k(r\cos \theta, r\sin \theta) = r^k \cos(k \theta)$. In particular, $h-h_0$ is harmonic and satisfies the boundary conditions
  \begin{align*}
      (h-h_k)(\cos \theta, \sin \theta)  & = (- \tfrac{d_{k,\rho}}{4-4k} + \tfrac{d_{k,\rho}}{4+4k}) \cos(k \theta), \\ (h-h_k)(\rho\cos \theta,  \rho\sin \theta),  &= ( \tfrac{d_{k,\rho}}{4+4k} \rho^{2+k} - \tfrac{d_{k,\rho}}{4-4k} \rho^{2-k} - \rho^k )  \cos(k \theta).
  \end{align*}
 With this information, we may compute $(h-h_k)$ explicitly. Indeed, due to the harmonicity of $(h-h_k)$ there must exist $\alpha_1,\alpha_2 \in \mathbb{R}$ such that $(h-h_k)(r \cos \theta, r \sin \theta) = (\alpha_1 r^k + \alpha_2 r^{-k}) \cos(k \theta)$. Taking into account the boundary conditions, we obtain the conditions $\alpha_1 + \alpha_2 = (- \tfrac{d_{k,\rho}}{4-4k} + \tfrac{d_{k,\rho}}{4+4k})$ and $\alpha_1 \rho^k + \alpha_2 \rho^{-k} = ( \tfrac{d_{k,\rho}}{4+4k} \rho^{2+k} - \tfrac{d_{k,\rho}}{4-4k} \rho^{2-k} - \rho^k )$, i.e.\ 
 \begin{align*}
     \begin{pmatrix}
         \alpha_1 \\ \alpha_2
     \end{pmatrix}  & = \begin{pmatrix}
         1 & 1 \\ \rho^k & \rho^{-k}
     \end{pmatrix}^{-1}  \begin{pmatrix}
         - \tfrac{d_{k,\rho}}{4-4k} + \tfrac{d_{k,\rho}}{4+4k} \\  \tfrac{d_{k,\rho}}{4+4k} \rho^{2+k} - \tfrac{d_{k,\rho}}{4-4k} \rho^{2-k} - \rho^k 
     \end{pmatrix} \\
     & = \frac{1}{1-\rho^{2k}} \begin{pmatrix}
         1  & - \rho^k \\ - \rho^{2k} & \rho^k
     \end{pmatrix}\begin{pmatrix}
         - \tfrac{d_{k,\rho}}{4-4k} + \tfrac{d_{k,\rho}}{4+4k} \\  \tfrac{d_{k,\rho}}{4+4k} \rho^{2+k} - \tfrac{d_{k,\rho}}{4-4k} \rho^{2-k} - \rho^k 
     \end{pmatrix}
    \\ &  = \frac{1}{1-\rho^{2k}} \begin{pmatrix}
         - \tfrac{d_{k,\rho}}{4-4k} + \tfrac{d_{k,\rho}}{4+4k} - \frac{d_{k,\rho}}{4+4k} \rho^{2+2k} + \frac{d_{k,\rho}}{4-4k} \rho^2 + \rho^{2k} \\  \frac{d_{k,\rho}}{4-4k} \rho^{2k} - \frac{d_{k, \rho}}{4+4k} \rho^{2k} +      \frac{d_{k,\rho}}{4+4k} \rho^{2+2k} - \frac{d_{k,\rho}}{4-4k} \rho^2 - \rho^{2k} \end{pmatrix}.
 \end{align*}
 Therefore, defining $\alpha_1(\rho) := \frac{1}{1-\rho^{2k}} ( - \tfrac{d_{k,\rho}}{4-4k} + \tfrac{d_{k,\rho}}{4+4k} - \frac{d_{k,\rho}}{4+4k} \rho^{2+2k} + \frac{d_{k,\rho}}{4-4k} \rho^2 + \rho^{2k})$ and $\alpha_2(\rho):=  \frac{1}{1-\rho^{2k}} (\frac{d_{k,\rho}}{4-4k} \rho^{2k} - \frac{d_{k, \rho}}{4+4k} \rho^{2k} +      \frac{d_{k,\rho}}{4+4k} \rho^{2+2k} - \frac{d_{k,\rho}}{4-4k} \rho^2 - \rho^{2k})$ we obtain from  \eqref{eq:30A} that
 \begin{equation*}
     (u_{\rho,k}- h_k)(x) = \frac{d_{k,\rho}}{4-4k} r^{2-k} \cos(k \theta) - \frac{d_{k,\rho}}{4+4k} r^{2+k}\cos(k \theta) + \alpha_1(\rho) r^k \cos(k\theta) + \alpha_2(\rho) r^{-k} \cos(k\theta).
  \end{equation*}
  Now note that for $x = (r \cos \theta, r \sin \theta)^T$ we have 
  $r^{\pm k} \cos(k \theta)= \mathrm{Re}(x_1+ ix_2)^{\pm k}$ 
  and thus 
  \begin{equation*}
      (u_{\rho,k}- h_k)(x) = \tfrac{d_{k,\rho}}{4-4k} |x|^2 \mathrm{Re}(x_1+ ix_2)^{-k} - \tfrac{d_{k,\rho}}{4+4k} |x|^2 \mathrm{Re}(x_1+ix_2)^k  + \alpha_1(\rho) \mathrm{Re}(x_1+ix_2)^k + \alpha_2(\rho) \mathrm{Re}(x_1+ix_2)^{-k}
  .\end{equation*}
  For $\ell, m \in \{1,2\}$ we have 
 $
      \partial^2_{x_\ell,x_m} \mathrm{Re}((x_1+ix_2)^{-k}) = \mathrm{Re} \frac{i^{\ell+m-2} k(k+1)}{(x_1+ix_2)^{k+2}}.
  $
  If we write 
   $x= (r \cos \theta, r \sin \theta)^T$, i.e.\ $x_1 - ix_2 = r e^{-i\theta}$ we obtain 
  \begin{equation}\label{eq.58E}
      \partial^2_{x_\ell,x_m} \mathrm{Re}((x_1+ix_2)^{-k}) = \frac{k(k+1)}{r^{k+2}} \mathrm{Re}(i^{\ell+m - 2} e^{-ik\theta}).
  \end{equation}
  As a result, $e(x):= \mathrm{Re}(x_1+ i x_2)^{-k}$ satisfies 
  $
      |D^2 e (x)| \leq \frac{2 k (k+1)} {|x|^{k+2}} \leq \frac{4k^2}{|x|^{k+2}}  
 $ for each $x \in \mathbb{R}^2 \setminus \{0 \}$.
  In a similar way, we may derive $|\nabla e(x)| \leq \sqrt{2} \frac{k}{|x|^{k+1}}$ and $|e(x)| \leq \frac{1}{|x|^k}$.
  Thus, we also obtain $|D^2 (|x|^2 e(x) )| \leq |x|^2 |D^2 e(x)| + 2 |\nabla |x|^2| \;  |\nabla e(x)| + |e(x)| \;  |D^2|x|^2| \leq \frac{4k^2}{|x|^k} + 4\sqrt{2} \frac{k}{|x|^k} + \frac{2}{|x|^k}$, which can again be estimated by $(6+ 4\sqrt{2})k^2|x|^{-k} \leq 14k^2|x|^{-k}$.
  This yields 
  \begin{equation*}
      |D^2 (u_{k , \rho} - h_k)(x)| \leq 14 k^2|x|^{-k} \frac{d_{k,\rho}}{4-4k} + 14 k^2 \frac{d_{k,\rho}}{4+4k} + 4k^2 \alpha_1(\rho) + \alpha_2(\rho) 4k^2 |x|^{-k-2}. 
  \end{equation*}
  Taking the $L^\infty$-norm on $A_{\rho,1}$ we obtain 
  \begin{equation*}
      \lVert D^2 (u_{k , \rho} - h_k)\rVert_{L^\infty(A_{\rho,1})} \leq 14 k^2 \rho^{-k} \frac{d_{k , \rho}}{ 4-4k} + 14k^2 \frac{d_{k, \rho}}{4+4k} + 4k^2 |\alpha_1(\rho)| + 4k^2\frac{|\alpha_2(\rho)|}{\rho^2} \rho^{-k}
  .\end{equation*}
  Going back to the definition of $\alpha_1(\rho)$ and $\alpha_2(\rho)$ we may estimate $|\alpha_1(\rho)| \leq   \frac{1}{1-\rho^{2k}} (d_{k,\rho} + \rho^{2k})$ as well as $\frac{|\alpha_2(\rho)|}{\rho^2} \leq \frac{1}{1-\rho^{2k}} (d_{k ,\rho} +  \rho^{2k-2})$. Here we have used the fact that the numerators $\frac{1}{4\pm4k}$ have absolute values of at most $\frac{1}{4}$ for each $k \geq 2.$  Using $\rho < \frac{1}{2}$ we obtain the sharper estimates $|\alpha_1(\rho)| \leq 2(d_{k,\rho} + \rho^{2k})$ and $\frac{|\alpha_2(\rho)|}{\rho^2} \leq 2 (d_{k ,\rho} +  \rho^{2k-2})$.
   We obtain again using $|\frac{1}{4\pm 4k}| \leq \frac{1}{4}$
for all $k \geq 2$  \begin{equation*}
      \lVert D^2 (u_{k , \rho} - h_k)\rVert_{L^\infty(A_{\rho,1})} \leq 23k^2( \rho^{-k} d_{k,\rho} + \rho^{k-2}). 
  \end{equation*}
  The claim follows.
\end{proof}
\begin{remark}\label{rem:1} Let $k \geq 2$ and $\rho \in (0,\frac{1}{2})$. 
    The estimate in the previous lemma implies also an estimate on $ \lVert D^2 u_{k,\rho} \rVert_{L^\infty}$. Indeed, we have an explicit form of $h_k$, given by $h_k(x)= \mathrm{Re}(x_1+i x_2)^{k}$. Using the formula in \eqref{eq.58E} we obtain $|D^2 h_k(x)| \leq 2k(k-1)|x|^{k-2}\leq 2k^2$ for all $x \in B_1(0)$, which yields 
    \begin{equation*}
        \lVert D^2 u_{k,\rho} \rVert_{L^\infty(A_{\rho,1}) } \leq 2k^2 + 23k^2 (\rho^{-k} d_{k, \rho} + \rho^{k-2}). 
    \end{equation*}
    The same estimate holds for $\lVert D^2 v_{k,\rho} \rVert_{L^\infty(A_{\rho,1}) }.$
 \end{remark}

\section{The mixed Poisson kernel on the punctured disk}\label{sec:4}

The goal of this section is to understand the asymptotics of solutions of $(BVP(g,\rho))$ as $\rho \to 0$. To this end we will use the Fourier expansion in \eqref{eq:20C}  (with $a_k,b_k$ as defined there).
Let $\rho \in (0, \frac{1}{4})$. Then the unique solution of $(BVP(g,\rho))$ is given by $w_\rho: A_{1,\rho} \to \mathbb{R},$
\begin{equation}\label{eq:71C}
    w_\rho(x) :=  \left( \fint_{\partial B_1} g \right) w_{0,\rho}(x) +\sum_{k = 1}^\infty a_{k} u_{k,\rho}(x) + b_{k} v_{k,\rho}(x), 
\end{equation}
where $w_{0,\rho}$ is as in Lemma \ref{lem:wrho0} and $u_{k,\rho},v_{k ,\rho}$ are as in Lemma \ref{lem:ukshovksho}.
Note that in order to verify the solution formula \eqref{eq:71C}, one needs to show that the series above is convergent in $H^2$, since the weak solution concept in Remark \ref{eq:rem2} is a $H^2$-concept. To see this, we can do the following computation that is based on the estimates for $d_{k,\rho}$ in Lemma \ref{lem:dkrhoestimate}
\begin{align}
  &  \sum_{k = 1}^\infty  \left\Vert a_{k} \Delta u_{k,\rho} + b_{k} \Delta v_{k,\rho} \right\Vert_{L^2(A_{\rho,1})}  
  \leq   \sum_{k = 1}^\infty |a_k| \; \lVert \Delta u_{k,\rho} \rVert_{L^2(A_{\rho,1})} +  |b_k| \; \lVert \Delta v_{k,\rho} \rVert_{L^2(A_{\rho,1})}   \nonumber \\ & \leq  \sum_{k = 1}^\infty \sqrt{2k\pi} \sqrt{d_{k,\rho}} (|a_k| + |b_k|)  = \sqrt{2\pi} \sqrt{d_{1,\rho}} (|a_1| + |b_1|)  + \sum_{k = 2}^\infty \sqrt{2k\pi} \sqrt{d_{k,\rho}} (|a_k| + |b_k|) \nonumber
  \\ & \leq  \sqrt{2\pi} \sqrt{d_{1,\rho}} (|a_1| + |b_1|)   + \sqrt{2\pi} \sqrt{\frac{16}{3}} \sum_{k = 2}^\infty k^2 \rho^{k-1}(|a_k| + |b_k|) \nonumber  \\ & \leq \sqrt{2\pi} \sqrt{d_{1,\rho}} (|a_1| + |b_1|) +  \frac{\sqrt{32}}{\sqrt{3\pi}} \rho \sum_{k = 2}^\infty  k^{-1} k^3(|a_k| + |b_k|)  \label{eq:67}
  \\ &= \sqrt{2\pi} \sqrt{d_{1,\rho}} (|a_1| + |b_1|) +  \frac{\sqrt{32}}{\sqrt{3\pi}} \rho  \left( \sum_{k = 2}^\infty \frac{1}{k^2}  \right)^\frac{1}{2} \left( \sum_{k = 2}^\infty k^6(|a_k| + |b_k|)^2 \right)^\frac{1}{2} \nonumber
  \\ & \leq \sqrt{2\pi} \sqrt{d_{1,\rho}} (|a_1| + |b_1|) +  8 \sqrt{2\pi} \rho \lVert \tilde{g}^{(3)} \rVert_{L^2(-\pi,\pi)} < \infty,  \label{eq:69C}
\end{align}
where we have used in the last step that $(|a_k|+ |b_k|)^2 \leq 2 (|a_k|^2 + |b_k|^2)$ and \eqref{eq:sumsofFouriercoeff} as well as $\sum\limits_{k = 1}^\infty \frac{1}{k^2} = \frac{\pi^2}{6}$. 

\begin{remark}\label{rem:5}
    Actually, we would have to prove more, namely 
    \begin{equation*}
        \sum_{k = 1}^\infty \lVert a_k \Delta u_{k, \rho } + b_k \Delta v_{k,\rho} \rVert_{H^2(A_{\rho,1})} < \infty.
    \end{equation*}
    This can be easily obtained as follows: For $k \in \mathbb{N}$ we have by elliptic regularity for some $C> 0$ independent of $\rho$
    \begin{align*}
      &  \lVert E(a_k \Delta u_{k, \rho } + b_k \Delta v_{k,\rho} )\rVert_{H^2(B_1(0))}  \\ &  \quad \leq C \lVert \Delta E(a_k \Delta u_{k, \rho } + b_k \Delta v_{k,\rho} )\rVert_{L^2(B_1(0))} + C\lVert a_k \cos(k \cdot) + b_k \sin(k\cdot) \rVert_{C^2((-\pi,\pi))}.
    \end{align*}
    The series over the first summands is easily seen to converge with the above computation \eqref{eq:69C} as $ \lVert \Delta E(a_k \Delta u_{k, \rho } + b_k \Delta v_{k,\rho} )\rVert_{L^2(B_1(0))} = \lVert a_k \Delta u_{k, \rho } + b_k \Delta v_{k,\rho} \rVert_{L^2(A_{\rho,1})}$. The series over the last summands is readily estimated by $\sum\limits_{k = 1}^\infty k^2 (|a_k|+ |b_k|)< \infty$ (as argued above, cf. \eqref{eq:67} and the subsequent  computations). 
\end{remark}

\begin{lemma}\label{lem.10}
   Let $g \in C^5(\partial B_1(0))$. For $\rho \in (0, \frac{1}{4})$ let $w_\rho \in C^{4,\alpha}(\overline{A_{1,\rho}})$ be the unique solution of $(BVP(g, \rho))$. Then for each $x \in B_1(0) $ we have 
   \begin{equation}\label{eq:limitwrho}
       \lim_{\rho \to 0} Ew_\rho(x) = \left(\fint_{\partial B_1}  g \right) (|x|^2 - 1 - |x|^2 \log |x|)+ h_g(x),
   \end{equation}
    where $h_g\in C^{4,\alpha}(\overline{B_1(0)})$ is the harmonic extension of $g$ on $\overline{B_1(0)}$. The convergence in \eqref{eq:limitwrho} also holds in the sense of $H^2(B_1(0))$ and uniformly in $\overline{B_1(0)}$. Moreover, if $w_0 \in H^2(B_1(0))$ is defined as the right hand side of \eqref{eq:limitwrho} and $c(\rho) := 1-\rho^2 + 2 \rho^2 \log \rho - 2 \rho^2 \log^2 \rho$, then there exists $C> 0$ independent of $\rho,g$ such that
    \begin{equation}\label{eq:71F}
        \lVert Ew_\rho - w_0 \rVert_{H^2(B_1(0))} \leq C \left( (1- \tfrac{1}{c(\rho)})\fint_{\partial B_1} g   +   \tfrac{1}{ \sqrt{|\log(2\rho)|}} \lVert g \rVert_{L^1(\partial B_1(0))} +  \sqrt{\rho} \left( \fint_{\partial B_1} g+ \lVert \tilde{g}^{(3)} \rVert_{L^2(-\pi,\pi)} \right)\right).  
 \end{equation}
\end{lemma}
\begin{proof}We work with the solution formula \eqref{eq:71C}.
Define $w_{0,0}(x) :=  |x|^2 - |x|^2 \log |x|$
and let $w_{0,\rho}$ be as in Lemma 
\ref{lem:wrho0}. One readily checks that $w_{0,0}$ and $w_{0,\rho}$ attain the same boundary values at $|x| = 1$ and hence $Ew_{0,\rho}- w_{0,0} \in H^2(B_1(0)) \cap H_0^1(B_1(0))$. As a result, we can use the equivalent norm in \cite[Corollary 2.29]{GGS}, i.e.\ we obtain a constant $C_0> 0$ independent of $g, \rho$ such that 
\begin{equation}\label{eq:72E}
    \lVert Ew_{0,\rho}- w_{0,0} \rVert_{H^2(B_1(0))} \leq C_0 \lVert \Delta (E w_{0,\rho}- w_{0,0}) \rVert_{L^2(B_1(0))}.
\end{equation}
Using now that $\Delta w_{0,0}(x) =- 4 \log |x|$ and $\Delta Ew_{0,\rho}(x) = -\frac{4}{c(\rho)} \log |x|  \chi_{A_{\rho,1}}(x)$ we obtain 
\begin{equation*}
    \int_{B_1(0)} (\Delta Ew_{0,\rho} - \Delta w_{0,0})^2 \; \mathrm{d}x = 16 (1- \tfrac{1}{c(\rho)})^2\int_{A_{\rho,1}} \log^2|x| \; \mathrm{d}x + 16 \int_{B_\rho(0)} \log^2|x| \; \mathrm{d}x .
\end{equation*}
Now notice that for $\eta \in (0,1)$
\begin{equation*}
    \int_{B_\eta(0)} \log^2|x| \; \mathrm{d}x = 2\pi \int_0^\eta r \log^2 r \; \mathrm{d}r \leq C_1 \eta, \quad \textrm{$C_1 := \sup_{s \in (0,1]} s \log^2s$}
 \end{equation*}
 and thus 
 \begin{equation*}
    \int_{B_1(0)} (\Delta Ew_{0,\rho} - \Delta w_{0,0})^2 \; \mathrm{d}x \leq  16 C_1 [(1- \tfrac{1}{c(\rho)})^2 +  \rho].
 \end{equation*}
 As a result, we obtain $\lVert\Delta Ew_{0,\rho} - \Delta w_{0,0} \rVert_{L^2} \leq C_2 (1- \frac{1}{c(\rho)} + \sqrt{\rho})$ for some $C_2> 0$ independent of $g, \rho$. With \eqref{eq:72E} we infer \begin{equation} 
\left\Vert E \left( \fint_{\partial B_1} g\right) w_{0,\rho}-  \left( \fint_{\partial B_1} g\right) w_{0,0} \right\Vert_{H^2(B_1(0))} \leq C_0C_2 (1- \tfrac{1}{c(\rho)} + \sqrt{\rho}). \label{eq:radialH2}
 \end{equation} In particular, $\lim\limits_{\rho \to 0 } E \left( \fint_{\partial B_1} g\right) w_{0,\rho} = \left( \fint_{\partial B_1} g\right) w_{0,0}$ in $H^2(B_1(0))$ and hence also uniformly due to the embedding $H^2(B_1(0)) \hookrightarrow C^0(\overline{B_1(0)})$ in dimension $2$. 
    We claim next that 
    \begin{equation*}
        \lim_{\rho \to 0 }  E\sum_{k = 1}^\infty a_k u_{k,\rho} + b_k v_{k, \rho}  + \left( \fint_{\partial B_1} g \right) - h_g = 0\qquad \textrm{in $H^2(B_1(0))$.} \label{eq:76}
    \end{equation*}
    To this end, note first that 
    \begin{equation*}
        E\sum_{k = 1}^\infty a_k u_{k,\rho} + b_k v_{k, \rho}  + \left( \fint_{\partial B_1} g \right) - h_g  = E w_\rho - \left( \fint_{\partial B_1} g \right) Ew_{0,\rho} + \fint_{\partial B_1 } g - h_g,
    \end{equation*}
    which is easily seen to lie in $H^2(B_1(0)) \cap H_0^1(B_1(0)).$ Hence, we may again use the equivalent norm in \cite[Corollary 2.29]{GGS} to show the claimed convergence.
With this and harmonicity of $h_g$ we obtain (using also the $H^2$-convergence of the series we already obtained in Remark   \ref{rem:5})
\begin{align*}
    &  \left\Vert  E\sum_{k = 1}^\infty a_k u_{k,\rho} + b_k v_{k, \rho}  + \left( \fint_{\partial B_1} g \right) - h_g  \right\Vert_{H^2(B_1(0))} \leq C \left\Vert  \Delta   E\sum_{k = 1}^\infty a_k u_{k,\rho} + b_k v_{k, \rho}  \right\Vert_{L^2(B_1(0))}
    \\& = C_0 \left\Vert  \Delta  \sum_{k = 1}^\infty a_k u_{k,\rho} + b_k v_{k, \rho}  \right\Vert_{L^2(A_{\rho,1})}
    =  C_0 \left\Vert   \sum_{k = 1}^\infty a_k \Delta u_{k,\rho} + b_k \Delta v_{k, \rho}  \right\Vert_{L^2(A_{\rho,1})}
    \\ & = C_0 \sum_{k = 1}^\infty \lVert a_k \Delta u_{k,\rho} + b_k \Delta v_{k, \rho}  \rVert_{L^2(A_{\rho,1})}.
\end{align*}
   Now we can use the estimate for the above series that we derived in \eqref{eq:69C} to find 
   \begin{align*}
       \left\Vert  E \sum_{k = 1}^\infty a_k u_{k,\rho} + b_k v_{k, \rho}  + \left( \fint_{\partial B_1} g \right) - h_g  \right\Vert_{H^2(B_1(0))} 
       \leq C_0\left(\sqrt{2\pi} \sqrt{d_{1,\rho}} (|a_1| + |b_1|) + 8 \sqrt{2\pi} \rho \lVert \tilde{g}^{(3)} \rVert_{L^2(-\pi,\pi)}\right).
   \end{align*}
   Using the estimate for $d_{1,\rho}$ in Remark \ref{remd1rhogegen0} and estimating $\rho \leq \sqrt{\rho}$ as well as $|a_1|, |b_1| \leq \lVert g \rVert_{L^1(\partial B_1(0))}$ we obtain some $C_3 > 0$ independent of $g,\rho$ such that
    \begin{equation*}
         \left\Vert  E \sum_{k = 1}^\infty a_k u_{k,\rho} + b_k v_{k, \rho}  + \left( \fint_{\partial B_1} g \right) - h_g  \right\Vert_{H^2(B_1(0))} \leq C_3  \left( \tfrac{1}{\sqrt{-\log(2\rho)}} \lVert g \rVert_{L^1(\partial B_1(0)} + \sqrt{\rho} \lVert \tilde{g}^{(3)} \rVert_{L^2(-\pi,\pi)}\right).
    \end{equation*}
  As a consequence of this and \eqref{eq:radialH2} we infer \eqref{eq:71F} (using that $w_0 = \left( \fint_{\partial B_1} g\right) w_{0,0} + h_g - \fint_{\partial B_1} g$). The uniform convergence to the limit in \eqref{eq:limitwrho} follows then again from the embedding $H^2(B_1(0)) \hookrightarrow C^0(\overline{B_1(0)}).$ 
\end{proof}

\begin{remark}\label{rem:7} We will now convert \eqref{eq:71F} into an easier estimate for small $\rho > 0$. Notice first that for $c(\rho)$ as in the previous lemma and $\rho_1 \in (0, \frac{1}{4})$ chosen such that $\frac{1}{2} < c(\rho) < 2$ for all $\rho \in (0, \rho_1)$ we have
$
    1- \frac{1}{c(\rho)} = \rho \frac{-\rho + 2 \rho \log \rho - 2\rho \log^2 \rho}{ c(\rho) } \leq \hat{C} \rho,
$
for some $\hat{C}> 0$ independent of $\rho$. 
Now choose $\hat{\rho} \in (0, \rho_1)$ in such a way that for $\rho \in (0, \hat\rho)$ we have $\hat{C} \rho + \sqrt{\rho} \leq \frac{1}{\sqrt{|\log(2\rho)}|}$. Thus, for $\rho \in (0, \hat{\rho})$ the estimate   \eqref{eq:71F} implies 
\begin{equation}\label{eq:85}
    \lVert E w_\rho - w_0 \rVert_{H^2(B_1(0))} \leq \frac{C}{\sqrt{|\log(2\rho)|}} \left(\left( \fint_{\partial B_1} g\right) + \lVert g \rVert_{L^1(\partial B_1(0))} + \lVert \tilde{g}^{(3)} \rVert_{L^2(-\pi,\pi)} \right), 
\end{equation}
for some $C> 0$ independent of $g,\rho$. 
\end{remark}

\begin{corollary}[Poisson kernel on the punctured disk] Let $g \in C^5(\partial B_1(0))$.
    Suppose that $w_\rho$ is the unique solution of $(BVP(g,\rho))$. Then $\lim\limits_{\rho \to 0} Ew_\rho$ exists in the sense of uniform convergence on $\overline{B_1(0)}$ and satisfies for $x \in B_1(0)$
    \begin{equation}\label{eq:85D}
        \lim\limits_{\rho \to 0} Ew_\rho(x) = \int_{\partial B_1(0)} \frac{1}{2\pi}\left( \frac{1-|x|^2}{|x-y|^2} + |x|^2- 1 - |x|^2 \log |x| \right) g(y) \; \mathrm{d}\mathcal{H}^1(y). 
    \end{equation}
\end{corollary}
\begin{proof}
    This follows directly from \eqref{eq:limitwrho} and the fact that $h_g(x) = \fint_{\partial B_1(0)} \frac{1-|x|^2}{|x-y|^2} g(y) \; \mathrm{d}\mathcal{H}^1(y)$ by the classical Poisson kernel for the harmonic equation. 
\end{proof}
In this way $K_*(x,y) := \frac{1}{2\pi}\left( \frac{1-|x|^2}{|x-y|^2} + |x|^2- 1 - |x|^2 \log |x| \right), (x \in B_1(0) \setminus \{0\}, y \in \partial B_1(0))$ can be seen as the Poisson kernel on the punctured disk. And indeed, for each $y \in \partial B_1(0)$ the function $K_*(\cdot,y)$ lies in $C^1(B_1(0))$ and satisfies 
\begin{equation*}
    \begin{cases}
        \Delta_x^2 K_* ( \cdot, y) = 0 & \textrm{on $B_1(0) \setminus \{0 \}$,} \\ 
        K_*(\cdot, y) = \delta_y, \Delta_x K_* (\cdot,y) = 0 & \textrm{on $\partial B_1(0)$,} \\
        K_*(0,y) = 0.
    \end{cases}
\end{equation*}
It is remarkable, but also not surprising given the findings in \cite{NakaiSario}, that the condition $\nabla_x K_*(0,y) =0$ is not fulfilled and hence the Dirichlet boundary conditions in the inner radius get lost as $\rho \to 0$. Indeed, one readily computes $\nabla_x K_*(0,y) = \frac{1}{2\pi} y$. This and $K_*(0,y)= 0$ imply that $K_*(\cdot ,y)$ changes sign in a neighborhood of $0$.

Moreover, if $w_0 \in H^2(B_1(0))$ is the right hand side of \eqref{eq:85D} then $w_0 \in C^1(B_1(0)), w_0(0)= 0$ and 
\begin{equation}\label{eq:87D}
    \partial_i w_0(0) =  \fint_{\partial B_1(0)} y_i g(y) \; \mathrm{d}\mathcal{H}^1(y) \qquad i = 1,2. 
\end{equation}
Hence, $\nabla w_0(0) \neq 0$ if $g$ is not orthogonal to $\mathrm{span}(\{x_1,x_2 \})$ in $L^2(\partial B_1(0))$. This induces a sign change around $0$, as we shall see in Corollary \ref{cor:1} below. 
\begin{remark}
 Let  $g \in \mathrm{span}(\{ x_1,x_2 \})^\perp \setminus \{0 \}.$ Then according to \eqref{eq:87D} one has $\nabla w_0(0)=0$. In order to investigate whether a sign change takes place around $x= 0$ one can compute $D^2w_0$ in a neighborhood of $0$. It turns out that $D^2 w_0$ is positive definite in a neighborhood of $0$ as $  D^2 (-|x|^2 \log |x|) = -(1+ 2 \log |x|) I - 2 (\frac{x}{|x|})(\frac{x}{|x|})^T$ has the dominating term $-\log |x| I$. This positive definiteness excludes sign changes for $w_0$ in a neighborhood of $0$. Unfortunately, this cannot be used to exclude sign changes of $Ew_\rho$, not even for suitably small $\rho$, due to the fact that $E w_\rho$ does not converge to $w_0$ in $C^2$-sense  (not even in $W^{2,\infty}$). These convergences do not even make sense as $E w_\rho, w_0 \not\in C^2$ and $w_0 \not \in W^{2,\infty}$, cf. also Remark \ref{eq:remtre}. Hence, the proof of Theorem \ref{thm:1b} cannot rely just on the limit problem $\rho \to 0$ but must take into account the behavior for $\rho > 0$.
\end{remark}
\subsection{Proof of Theorem \ref{thm:1}}\label{sec:5}
We start the proof with a consequence of the Poisson kernel formula in Lemma \ref{lem.10}, which we already announced in Remark \ref{rem:conjvorbereiten}.
\begin{corollary}\label{cor:1}
    Let $g \in C^5(\overline{B_1(0)})$ be such that $g$ is not $L^2(\partial B_1(0))$-orthogonal to $\mathrm{span}(\{x_1,x_2\})$. Then there exists $\rho_0 \in (0, \frac{1}{4})$ such that the unique solution of $(BVP(g, \rho))$ changes sign for all $\rho \in (0, \rho_0)$. 
\end{corollary}
\begin{proof} Let again $w_\rho$ be the unique solution of $(BVP(g,\rho))$. Assume for a contradiction that there exists a sequence $(\rho_n)_{n \in \mathbb{N}} \subset (0,\frac{1}{4}), \rho_n \to 0$ such that for all $n \in \mathbb{N}$ one has $w_{\rho_n} \geq 0$ and thus also $E w_{\rho_n} \geq 0$. We now pass to the limit $n \to \infty$ and obtain with \eqref{eq:85D} that $w_0: B_1(0) \to \mathbb{R}$ given by the right hand side of \eqref{eq:85D} must satisfy $w_0 \geq 0$. In particular, since $w_0(0)= 0$ the function $w_0$ attains a minimum at $x= 0$. 
Due to the fact that $w_0 \in C^1(B_1(0))$ we also infer $\nabla w_0(0) = 0$. By \eqref{eq:87D} this implies that $g$ is orthogonal to $\mathrm{span}(\{x_1,x_2 \})$, a contradiction. 
    \end{proof}

\begin{proof}[Proof of Theorem \ref{thm:1}]
\phantom{.}
\begin{flushleft}
    \textbf{Step 1.} We prove assertion (a).
\end{flushleft}
 Suppose that $u \in C^{4,\alpha}(\overline{A_{\rho,1}})$ is a solution of $(BVP(1,\rho))$. Then by uniqueness (cf. Remark \ref{eq:rem2}) $u$ must be radial. We first claim that $\Delta u$ must have a strict sign on $A_{\rho,1}$, i.e.\ either $\Delta u > 0$ or $\Delta u <0$. Indeed, if not then there exists $x_0 \in A_{\rho,1}$ such that $\Delta u(x_0)= 0$. Define $\eta := |x_0| \in (\rho, 1)$. Due to radiality, we infer $\Delta u \vert_{\partial B_\eta(0)} \equiv 0$. This and the fact that $\Delta u\vert_{\partial B_1(0)} =0$ imply that $\Delta u \in C^2(\overline{A_{\eta,1}})$ is a harmonic function that vanishes on $\partial A_{\eta,1}$. We deduce that $\Delta u \equiv 0$ on $\overline{A_{\eta,1}}$ and hence $\Delta u$ is harmonic on $A_{\rho,1}$ and vanishes on a nonempty open subset of $A_{\rho,1}$. By unique continuation, this implies $\Delta u \equiv 0$ on $A_{\rho,1}$. But then  $ u\vert_{\partial A_{\rho,1}} \geq 0$ and the maximum principle yield $u \geq 0$ in $\overline{A_{\rho,1}}$. In particular, $u$ is a nonnegative nonconstant harmonic function attaining its minimal value $0$ on $\partial B_\rho(0)$. But then Hopf's lemma yields $\partial_\nu u < 0$ on $\partial B_\rho(0)$, which contradicts the boundary conditions. We conclude that either $\Delta u > 0$ in $A_{\rho,1}$ or $\Delta u < 0$ in $A_{\rho,1}$. In the latter case, the maximum principle yields that $u$ must attain its minimum on $\partial A_{\rho,1}$ and thus $u \geq 0$. Hence, we infer $\Delta u > 0$ on $A_{\rho,1}$. Using the formula for the radial Laplacian and defining the radial profile $u_0(r) := u(re_1)$ we obtain $\frac{1}{r} \frac{d}{dr} (r u_0'(r)) > 0$ and thus $f: [\rho,1] \to \mathbb{R},r \mapsto r u_0'(r)$ is a nondecreasing function. Given that $f(\rho) = 0$ we obtain $f(r) \geq 0$ on $[\rho,1]$ and infer $u_0'(r ) \geq 0$ on $[\rho,1]$. As a result, we have $u_0(r) \geq u_0(\rho) =0$ for all $r \in [\rho,1]$. 
 Radiality of $u$ implies $u \geq 0$. The claim follows.  
 \begin{flushleft}
     \textbf{Step 2.} We prove assertion (b). 
 \end{flushleft}
 Define for $\varepsilon> 0$ the function $g_\varepsilon : \partial B_1(0) \to \mathbb{R}, x \mapsto 1+ \varepsilon x_1$. Clearly, $g_\varepsilon \to 1$ in $C^5(\partial B_1(0))$ as $\varepsilon \to 0$. The existence of $\rho_\varepsilon$ as in the claim is now guaranteed by Corollary \ref{cor:1}, since 
 \begin{equation*}
    \int_{\partial B_1(0)} g_\varepsilon(x) x_1 \; \mathrm{d}\mathcal{H}^1(x) = \pi \varepsilon \neq0 
 \end{equation*}
 and thus $g_\varepsilon$ is not orthogonal to $\mathrm{span}(\{x_1,x_2 \})$ in $L^2(\partial B_1(0)).$
\end{proof}

\section{Proof of Theorem \ref{thm:1b}}\label{sec:6}
Suppose that $g \in C^5(\partial B_1(0))$ is such that $g \perp  \mathrm{span} \{ x_1,x_2 \}$ in $L^2(\partial B_1(0))$. Defining again $\tilde{g}(\theta) := g (\cos(\theta), \sin(\theta))$ this implies 
\begin{equation*}
    \int_{-\pi}^\pi \tilde{g}(\theta) \cos \theta  \; \mathrm{d}\theta =  \int_{-\pi}^\pi \tilde{g}(\theta) \sin \theta  \; \mathrm{d}\theta = 0.
\end{equation*}
 Hence, one readily infers that $a_1 = b_1 = 0$ in the Fourier expansion \eqref{eq:20C}. Thus, 
\begin{equation*}
    \tilde{g}(\theta) = \fint_{\partial B_1} g + \sum_{k = 2}^\infty a_{k} \cos(k \theta) + b_{k} \sin(k\theta) . 
\end{equation*}
The harmonic extension $h_g \in C^{4,\alpha}(\overline{B_1(0)})$ of $g$ on $\overline{B_1(0)}$ satisfies for each $r \geq 0$ and $\theta \in \mathbb{R}$
\begin{equation}\label{eq:53a}
    h_g(r \cos \theta, r \sin \theta) = \fint_{\partial B_1} g + \sum_{k = 2}^\infty a_{k} r^{k} \cos(k \theta) + b_{k} r^{k} \sin(k\theta). 
\end{equation}
Moreover, the unique solution of $(BVP(g,\rho))$ is given by $w_\rho: A_{\rho,1} \to \mathbb{R}$ through
\begin{equation}\label{eq:54a}
    w_\rho(x) =  \left( \fint_{\partial B_1} g \right) w_{0,\rho}(x) +\sum_{k = 2}^\infty a_{k} u_{k,\rho}(x) + b_{k} v_{k,\rho}(x) ,
\end{equation}
where $w_{0,\rho}$ is as in Lemma \ref{lem:wrho0} and $u_{k,\rho},v_{k,\rho}$ as in Lemma \ref{lem:ukshovksho}. 
Before we start with the proof of Theorem \ref{thm:1b}, we discuss some consequences of the smallness assumption $\frac{\lVert \tilde{g}^{(3)}\rVert_{L^2(-\pi,\pi)}}{\int_{\partial B_1} g}< \frac{\sqrt{3}}{8\pi^2}$. 

\begin{lemma}\label{lem:12}
    Let $X$ be as in Theorem \ref{thm:1b} and $g \in X \setminus \{0 \}$ be a nonnegative function such that $\frac{\lVert \tilde{g}^{(3)}\rVert_{L^2(-\pi,\pi)}}{\int_{\partial B_1} g}< \frac{\sqrt{3}}{8\pi^2}$. Then $g> 0$ on $\partial B_1(0)$ and for each in $x \in \overline{B_1(0)} \setminus \{0 \}$ we have $|h_g(x) - \fint_{\partial B_1} g| < \frac{1}{2}\left( \fint_{\partial B_1} g \right) |x|^2$.
\end{lemma}
\begin{proof}
    Using \eqref{eq:53a} and writing $r^k \cos(k\theta) = \mathrm{Re}(x_1 + i x_2)^k $ and $r^k \sin(k\theta) = \mathrm{Im}(x_1 + i x_2)^k$ we infer that 
    $
        h_g(0) = \fint_{\partial B_1} g , \nabla h_g(0) = 0.
    $
    As a result we have for $x \in  \overline{B_1(0)}$
    \begin{equation*}
         \left\vert h_g(x)  - \fint_{\partial B_1}  g \right\vert = |h_g(x) - h_g(0) - \nabla h_g(0) (x-0)| \leq \lVert D^2h_g \rVert_{L^\infty} |x|^2.
    \end{equation*}
   Now suppose that $x \in \overline{B_1(0)} \setminus \{ 0 \}$. Estimating $\lVert D^2 h_g \rVert_{L^\infty(B_1(0))}$  with  Lemma \ref{lem:5C} we obtain, using our assumption 
   \begin{equation*}
    \left\vert h_g(x)  - \fint_{\partial B_1}  g \right\vert \leq \frac{2\pi}{\sqrt{3}} \lVert \tilde{g}^{(3)}\rVert_{L^2(-\pi,\pi) } |x|^2 < \frac{1}{4\pi} \left( \int_{\partial B_1} g \right) |x|^2 =  \frac{1}{2}\left( \fint_{\partial B_1} g \right) |x|^2.
   \end{equation*}
   and the second estimate follows. It remains to show that $g > 0$ on $\partial B_1(0)$. 
   For $x \in \partial B_1(0)$ we have 
    \begin{equation*}
         g(x) = h_g(x) = h_g(x) - \fint_{\partial B_1} g + \fint_{\partial B_1 } g > - \frac{1}{2}\left(\fint_{\partial B_1} g \right) |x|^2 +  \fint_{\partial B_1} g = \frac{1}{2}\left(\fint_{\partial B_1} g \right) > 0.
    \end{equation*}
     The claim follows. 
\end{proof}

\begin{proof}[Proof of Theorem \ref{thm:1b}.]
Let $g \in C^5(\partial B_1(0))$ be nonnegative and let $w_\rho$ be the unique solution of $(BVP(g,\rho))$. 
  We have to choose $\rho_0 \in (0, \frac{1}{4})$ such that for $\rho  \in (0, \rho_0)$  we have $w_\rho\geq 0$ on $A_{\rho,1}$.  Let as above $c(\rho) := 1- \rho^2 + 2\rho^2 \log \rho - 2 \rho^2 \log \rho$
and choose $\hat\rho$ as in Remark \ref{rem:7}. In particular, for $\rho \in (0, \hat\rho)$ we have $\frac{1}{2}< c(\rho) <2$ and the estimate \eqref{eq:85} for some constant $C> 0$ independent of $g, \rho$. 
  Let $\delta := 
    \exp \left(-   1 -  \frac{391\pi}{\sqrt{3}} \frac{\lVert \tilde{g}^{(5)} \rVert_{L^2}}{\fint_{\partial B_1} g}  - \frac{2\pi}{\sqrt{3}} \frac{\lVert \tilde{g}^{(3)} \rVert_{L^2}}{\fint_{\partial B_1} g} \right)$ (where all $L^2$-norms are meant to be computed on $(-\pi,\pi)$). We will now show that $\rho_0= \min \left\lbrace \hat\rho, \frac{1}{2} \exp\left(-4C^2D^2\frac{ ( \fint_{\partial B_1} g+ \lVert g \rVert_{L^1(\partial B_1(0))} + \lVert \tilde{g}^{(3)} \rVert_{L^2(-\pi,\pi)} )^2 }{(\fint_{\partial B_1 } g)^2 \delta^4} \right) \right\rbrace$ does the job [where $C> 0$ is the constant in \eqref{eq:85} and $D > 0$ is the operator norm of the inclusion $H^2(B_1(0)) \hookrightarrow C^0(\overline{B_1(0)})$].  Now let $\rho \in (0,\rho_0)$ and $x \in A_{\rho,1}$ 
    \begin{flushleft}
        \textbf{Case 1.} $  |x| < \delta$ (only relevant if $\delta > \rho$). 
    \end{flushleft}
   Define $f: [0 , \delta ] \to \mathbb{R}$ via 
 \begin{equation*}
     f(t) := \begin{cases} c(\rho) w_{\rho}(t \tfrac{x}{|x|}) & t  \in [\rho, \delta],
\\ 0 & t < \rho.
     \end{cases}
 \end{equation*}
 Note that $f \in C^{1,1}([0,\delta])$ since by Remark \ref{rem:1} we have $w_{\rho} \in C^{1,1}$ and $w_{\rho} =\partial_\nu w_{\rho} = 0$ on $\partial B_{\rho}(0)$. 
 We will show that $f$ is convex on $[0, \delta ]$ by proving $f''(t) \geq 0$ for a.e. $t \in [0, \delta ]$. If this is shown one can infer from the convexity that $c(\rho) w_{\rho}(x) = f(|x|) \geq f(0) + f'(0)(|x|- 0) = 0$ and thus $w_\rho(x) \geq 0$. 
 We turn to the calculation of $f''(t)$. For $t < \rho$ we clearly have  $f''(t) = 0$. Since $\{ \rho \}$ is a null set it can safely be disregarded. Only the case of $t > \rho$ remains. Observe with \eqref{eq:54a} that
 \begin{equation*}
     f''(t) =  \left( \fint_{\partial B_1} g \right) \frac{d^2}{dt^2} (c(\rho) w_{0,\rho} (t \tfrac{x}{|x|}))  + c(\rho) \sum_{k = 2}^\infty a_{k} \frac{x^T D^2u_{k, \rho}(t \frac{x}{|x|}) x}{|x|^2} + b_{k}  \frac{x^T D^2v_{k, \rho}(t \frac{x}{|x|}) x}{|x|^2}. \label{eq:80A}
 \end{equation*}
 Now, by Lemma \ref{lem:6} we have $\frac{d^2}{dt^2} (c(\rho) w_{0,\rho} (t \tfrac{x}{|x|})) \geq -2 \log t - 2 \geq-  2\log( \delta ) - 2 $. Furthermore, by Remark \ref{rem:1} we have $\lVert D^2 u_{k, \rho} \rVert_{L^\infty(A_{\rho,1})} \leq 2k^2 + 23 k^2 (\rho^{-k} d_{k,\rho} + \rho^{k-2})$ (and the same estimate for $\lVert D^2 v_{k, \rho} \rVert_{L^\infty(A_{\rho,1})}$). 
 Using this to estimate the quadratic forms in \eqref{eq:80A} and the previous findings we obtain 
 \begin{equation}\label{eq:81}
     f''(t) \geq  \left( \fint_{\partial B_1} g \right)(-2 \log(\delta) - 2) - c(\rho) \sum_{k = 2}^\infty (|a_{k}| + |b_{k}|) (2k^2 + 23 k^2 (\rho^{-k} d_{k,\rho} + \rho^{k-2})).
 \end{equation}
  By Lemma \ref{lem:dkrhoestimate} we may further estimate $\rho^{-k} d_{k,\rho} \leq 16k^2\rho^{k-2}$, i.e.\ $\rho^{-k} d_{k,\rho} + \rho^{k-2} \leq 17k^2 \rho^{k-2} \leq 17k^2$.
  Thus
  \begin{align*}
      \sum_{k = 2}^\infty & (|a_k| + |b_k|) 23 k^2 (\rho^{-k} d_{k ,\rho} + \rho^{k-2})  \leq 391 \sum_{k = 2}^\infty k^4(|a_k| + |b_k|) = 391 \sum_{k = 2}^\infty k^{-1} k^5(|a_k| + |b_k|)
      \\& \leq 391 \sqrt{\sum_{k = 1}^\infty \frac{1}{k^2}} \sqrt{\sum_{k = 1}^\infty k^{10}(|a_k| + |b_k|)^2} \leq  \frac{391 \pi}{\sqrt{6}} \sqrt{\sum_{k = 1}^\infty 2k^{10}(|a_k|^2 + |b_k|^2)} \leq 
    \frac{391 \pi}{\sqrt{3}} \lVert \tilde{g}^{(5)} \rVert_{L^2(-\pi,\pi)}.
  \end{align*}
 With the same technique we can estimate (see also \eqref{eq:2k^2} and the following)
 \begin{align*}
       \sum_{k= 2}^\infty 2k^2 (|a_{k}| + |b_{k}|) 
     \leq  \frac{2\pi}{\sqrt{3}} \lVert \tilde{g}^{(3)} \rVert_{L^2(-\pi,\pi)}.
 \end{align*}
 Hence we infer from \eqref{eq:81} and $c(\rho) < 2$ (since $\rho < \bar\rho$) 
 \begin{equation*}
     f''(t)  \geq \left( \fint_{\partial B_1} g \right)(-2 \log( \delta) - 2) -2 \left( \frac{391\pi}{\sqrt{3}} \lVert \tilde g^{(5)} \rVert_{L^2(-\pi,\pi)} + \frac{2\pi}{ \sqrt{3}} \lVert \tilde{g}^{(3)} \rVert_{L^2(-\pi,\pi)} \right). \label{eq:85}
 \end{equation*}
 Recalling the choice of $\delta$ we find $f''(t) \geq 0$. The convexity follows and thus we infer $w_\rho(x) \geq 0$ as explained above. 
 \begin{flushleft}
     \textbf{Case 2.} $|x| \geq \delta$.
 \end{flushleft}
Now let $w_0 \in H^2(B_1(0))$ be defined as in Lemma \ref{lem.10}. Using Remark  \ref{rem:7} and denoting by $D$ the operator norm of the inclusion $H^2(B_1(0)) \hookrightarrow C^0(\overline{B_1(0)})$ we have 
\begin{equation}\label{eq:105E}
    w_\rho(x) \geq w_0(x) - |w_\rho(x) - w_0(x)| \geq w_0(x) - \frac{CD}{\sqrt{|\log(2\rho)|}} \left( \fint_{\partial B_1} g+ \lVert g \rVert_{L^1(\partial B_1(0))} + \lVert \tilde{g}^{(3)} \rVert_{L^2(-\pi,\pi)} \right). 
\end{equation}
Next we estimate $w_0(x)$ from below using Lemma \ref{lem:12} as follows
\begin{align*}
    w_0(x)  & = \left( \fint_{\partial B_1} g \right) (|x|^2 - |x|^2 \log |x|) + h_g(x) - \left(\fint_{\partial B_1 }g \right)
    \\ & \geq \left( \fint_{\partial B_1} g \right) (|x|^2 - |x|^2 \log |x|)-  \left\vert  h_g(x) - \left(\fint_{\partial B_1 }g \right) \right\vert 
    \\ & = \left( \fint_{\partial B_1} g \right) (|x|^2 - |x|^2 \log |x|) - \frac{1}{2} \left( \fint_{\partial B_1} g \right) |x|^2 \geq \frac{1}{2}\left( \fint_{\partial B_1} g \right) |x|^2  \geq \frac{1}{2}\left( \fint_{\partial B_1} g \right) \delta^2. 
\end{align*}
Hence we obtain with \eqref{eq:105E} that 
\begin{equation*}
    w_\rho(x) \geq \frac{1}{2}\left( \fint_{\partial B_1} g \right) \delta^2 - \frac{CD}{\sqrt{|\log(2\rho)|}} \left( \fint_{\partial B_1} g+ \lVert g \rVert_{L^1(\partial B_1(0))} + \lVert \tilde{g}^{(3)} \rVert_{L^2(-\pi,\pi)} \right).
\end{equation*}
Our choice of $\rho_0$ as above implies that this expression is nonnegative. The claim follows. 
\end{proof}

\begin{remark}
  Examining the choice of $\rho_g:= \rho_0(g)$ in the beginning of the previous proof, we obtain that $\frac{1}{\rho_g}$ can be bounded above by a continuous and monotone expression in $\frac{ \lVert g \rVert_{C^5(\partial B_1(0))}}{\int_{\partial B_1} g}$. In particular, if $(g_n)_{n \in \mathbb{N}}$ is a bounded sequence in $C^5(\partial B_1(0))$ and $\int_{\partial B_1} g_n$ is bounded below by a positive constant, then $\rho_{g_n}$ can be bounded below uniformly in $n$. 
\end{remark}

\subsection{Discussion of the smallness assumption}
As mentioned, we have to leave the question open whether the assumption  $\frac{\lVert \tilde{g}^{(3)}\rVert_{L^2(-\pi,\pi)}}{\int_{\partial B_1} g}< \frac{\sqrt{3}}{8\pi^2}$ can be removed in Theorem \ref{thm:1b}. To challenge the smallness assumption we specialize on the case $g:\partial B_1(0) \to \mathbb{R}, x \mapsto c_0 + \alpha_1 x_1^2 + \alpha_2 x_2^2 + \alpha_3 x_1 x_2$
for $c_0, \alpha_1,\alpha_2, \alpha_3 \in \mathbb{R}$ chosen in such a way that $g > 0$ on $\partial B_1(0)$. Note that due to the fact that $x_1^2 + x_2^2 = 1$ on $\partial B_1(0)$ we may define $\beta_1 := \alpha_1 - \alpha_2, \beta_2 := \alpha_3$ and $c := c_0 + \alpha_2$ and obtain the representation 
\begin{equation}\label{gdef}
     g(x) = c+  \beta_1 x_1^2 + \beta_2 x_1x_2 \qquad (x \in \partial B_1(0)).
\end{equation}
For such $g$ we can prove the preservation of positivity for small $\rho$ without any further smallness assumption.

\begin{proposition}
     Let $g \in C^5(\partial B_1(0))$ be positive and given by \eqref{gdef} for some $c,\beta_1,\beta_2 \in \mathbb{R}$. Then there exists $\rho_g \in (0, \frac{1}{4})$ such that the unique solution of $(BVP(g, \rho))$ does not change sign for any $\rho  \in (0,\rho_g)$.
\end{proposition}
\begin{proof}
    Let $g \in C^5(\partial B_1(0))$ be as in the statement and let $w_\rho$ be the unique solution of $(BVP(g,\rho))$.  
    Again we have to choose $\rho_0$ such that for $\rho  \in (0, \rho_0)$ small enough we have $w_\rho\geq 0$ on $A_{\rho,1}$. Let $c(\rho) := 1- \rho^2 + 2\rho^2 \log \rho - 2 \rho^2 \log \rho$
and let again $\bar\rho < \frac{1}{4}$ be such that for all $\rho \in (0, \bar\rho)$ we have $\frac{1}{2}< c(\rho) < 2$. Now we assume the opposite, i.e.\ there exists a sequence $(\rho_n)_{n \in \mathbb{N}} \subseteq (0, \rho_1)$ such that $\rho_n \to 0$ and $x_n \in A_{\rho_n,1}$ such that $w_{\rho_n}(x_n)<0$. 
  Choose again $\delta := 
    \exp \left(- 1 - \frac{391\pi}{\sqrt{3}} \frac{\lVert \tilde{g}^{(5)} \rVert_{L^2}}{\fint_{\partial B_1} g}  - \frac{2\pi}{\sqrt{3}} \frac{\lVert \tilde{g}^{(3)} \rVert_{L^2}}{\fint_{\partial B_1} g} \right)$ (again with all $L^2$-norms being computed on $(-\pi,\pi)$).  
    \begin{flushleft}
        \textbf{Case 1.} $|x_n| < \delta$ for some $n \in \mathbb{N}$
    \end{flushleft}
   Following the lines of Case 1 in Theorem \ref{thm:1b} with $\rho  = \rho_n$, which did not require the smallness assumption at all, we obtain $w_{\rho_n}(x_n) \geq 0$, a contradiction. 
    \begin{flushleft}
        \textbf{Case 2.} $|x_n| \geq \delta $ for all $n \in \mathbb{N}$
    \end{flushleft}
    Up to a subsequence (no relabeling) we may now assume $x_n \to x_0 = (x_{0,1},x_{0,2})^T$ for some $\delta \leq |x_0|\leq 1$. The fact that $w_{\rho_n}(x_n)< 0$ and the uniform convergence of $(w_{\rho_n})_{n \in \mathbb{N}}$ (cf. Lemma \ref{lem.10}) implies
    \begin{equation}
      0 \geq    \lim_{n \to \infty} w_{\rho_n}(x_n) = \left( \fint_{\partial B_1} g \right) (|x_0|^2 - |x_0|^2 \log |x_0| - 1) + h_g(x_0) \label{eq:114}
    \end{equation}
    Note that $|x_0| = 1$ is impossible because in this scenario the right hand side would yield $g(x_0) > 0$, a contradiction. Now we use \eqref{gdef} to infer that
    \begin{equation}\label{eq:10Acht}
        \fint_{\partial B_1} g = c + \tfrac{\beta_1}{2}, \qquad h_g(x) = c + \beta_1 x_1^2 - \tfrac{\beta_1}{2} (|x|^2 -1) + \beta_2 x_1 x_2 \quad \textrm{for all $x \in B_1(0).$}
    \end{equation}
    Plugging this into \eqref{eq:114} yields 
    \begin{align*}
        0 &\geq (c + \tfrac{\beta_1}{2}) (|x_0|^2 - |x_0|^2 \log |x_0| -1) + c + \beta_1 x_{0,1}^2 - \tfrac{\beta_1}{2} (|x_0|^2 -1 ) + \beta_2 x_{0,1} x_{0,2}
       \\ & = c |x_0|^2 + \beta_1 x_{0,1}^2  +  \beta_2 x_{0,1} x_{0,2} + (c+ \tfrac{\beta_1}{2}) (-|x_0|^2 \log |x_0| ) .
    \end{align*}
    Now, looking at the first three summands we obtain $c |x_0|^2 + \beta_1 x_{0,1}^2  +  \beta_2 x_{0,1} x_{0,2} = |x_0|^2 (c + \beta_1 (\frac{x_{0,1}}{|x_0|})^2 + \beta_2 \frac{x_{0,1}}{|x_0|} \frac{x_{0,2}}{|x_0|}) = |x_0|^2 g(\frac{x_0}{|x_0|}) >0$. Hence, we obtain
    $
        0 > (c+ \tfrac{\beta_1}{2}) (-|x_0|^2 \log |x_0|) ) .
$
    Recalling from \eqref{eq:10Acht} that $c+ \tfrac{\beta_1}{2} = \fint_{\partial B_1} g > 0$ this is a contradiction. The claim follows. 
\end{proof}
\begin{remark}
We have seen that for functions of the  form in \eqref{gdef} no smallness assumption on $\frac{\lVert \tilde{g}^{(3)}\rVert_{L^2(-\pi,\pi)}}{\int_{\partial B_1} g}$ is required. We remark at this point that this quotient can also not be arbitrarily large for functions of this form. This can be seen if we specialize on the case $\beta_2 = 0$. Observing that 
$
    \tilde{g}(\theta) = c + \beta_1 \cos^2 (\theta) = c+ \tfrac{1}{2}\beta_1 + \tfrac{1}{2} \beta_1 \cos(2\theta)
$
we obtain $\lVert \tilde{g}^{(3)} \rVert_{L^2(-\pi,\pi)}  = 4 |\beta_1| \sqrt{\pi}$ and thus 
\begin{equation*}
    \frac{\lVert \tilde{g}^{(3)} \rVert_{L^2(-\pi,\pi)}}{\int_{\partial B_1} g} = \frac{1}{2\pi } \frac{4|\beta_1| \sqrt{\pi}}{c + \frac{\beta_1}{2}}.  
\end{equation*}
Now, if $\beta_1 \geq 0$, any choice of $c> 0$ ensures positivity of $g$ (but $c \leq 0$ would not be admissible). Hence, the above quotient is bounded by $\frac{4}{\sqrt{\pi}}$ and this bound is also sharp. In the case $\beta_1 < 0$ we must have $c> |\beta_1|$ to ensure positivity of $g$. Using that in this case $ c+ \frac{\beta_1}{2}> |\beta_1| + \frac{\beta_1}{2} = \frac{|\beta_1|}{2}$ we also obtain the upper bound $\frac{4}{\sqrt{\pi}}.$ 
\end{remark}
\appendix
\section{Appendix: Sign changes for the pure Dirichlet problem}\label{app:Dirichlet}
The goal of this appendix is to look at sign changing properties of the pure Dirichlet problem \eqref{eq:2}. We will discuss that for $\rho \to 0$ the solutions $w_\rho$ of \eqref{eq:2} will approach a limit configuration $w_0$ of the form
\begin{equation*}
    w_0(x) = \int_{\partial B_1(0)} g(y) K_0(x,y) \; \mathrm{d}\mathcal{H}^1(y),
\end{equation*}
where $K_0$ is called the \emph{Poisson kernel for the Dirichlet problem on the punctured disk}. This formula is consistent with the solution formula \cite[(5.21)]{GGS} for polyharmonic problems. The formula there even treats a more general case where nonzero boundary derivatives are prescribed. In this general case one would obtain another Poisson kernel for the representation of the derivatives (called $L$ in \cite[(5.21)]{GGS}), whose sign shall not be part of our discussion. 

In \cite{NakaiSario}, Green's function of the pure biharmonic Dirichlet problem on annuli $A_{\rho,1}$ has been studied. In the limit case $\rho \to 0$ one obtains Green's function on the punctured disk $B_1(0) \setminus \{0 \}$ which is given by 
$
    G_0(x,y) = G(x,y) - 16 \pi G(x,0) G(0,y), (x,y \in B_1(0) \setminus \{0 \}),
$
where $G$ is Green's function for the biharmonic operator on $B_1(0)$ with Dirichlet boundary. 
Recall from Boggio's formula that $G$ is given by (cf. \cite[p.10]{GGS})
\begin{equation*}
    G(x,y) = \frac{1}{8\pi} |x-y|^2 \int_1^{\left\vert |x| y - \frac{x}{|x|} \right\vert \big/ |x-y|} \frac{v^2-1}{v} \; \mathrm{d}v.
\end{equation*}
In particular, one readily checks that
\begin{equation}\label{eq:Greenx0}
    G(x,0)= \frac{1}{16\pi} ( 2|x|^2 \log |x| + 1- |x|^2).
\end{equation}
 With this information we may form the Poisson kernel on the punctured disk $K_0(x,y) :=  \nabla_y \Delta_y G_0(x,y) \cdot y$ for $x \in B_1(0) \setminus \{0 \}, y \in \partial B_1(0)$ (see also \cite{Nicolesco}). With this formula at hand we compute
\begin{equation}\label{eq:132}
    K_0(x,y) = K(x,y)- 16\pi G(x,0) K(0,y)  \quad (x \in B_1(0), y \in \partial B_1(0)),
\end{equation}
where $K$ is the Poisson kernel of the biharmonic operator on $B_1(0)$. From \cite[(5.22)]{GGS} we infer that $K(x,y)= \frac{1}{4\pi}\frac{(1-|x|^2)^2}{|x-y|^4} (2- 2x\cdot y) = \frac{1}{2\pi} \frac{(1-|x|^2)^2}{|x-y|^4} ( 1- x \cdot y)$ where ``$\cdot$'' denotes the dot product in $\mathbb{R}^2$. In particular we have $K(0,y) = \frac{1}{2\pi}$ and thus \eqref{eq:132} and  \eqref{eq:Greenx0} yield
\begin{equation*}
    K_0(x,y)= \frac{1}{2\pi}  \left( \frac{(1-|x|^2)^2}{|x-y|^4} ( 1- x \cdot y) -  2 |x|^2 \log |x| - 1 + |x|^2 \right). 
\end{equation*}
Based on this formula one readily checks that for each $y \in \partial B_1(0)$ one has $K_0(\cdot, y) \in C^1(B_1(0))$ and $K_0(0,y)= 0$ as well as $\nabla_x K_0(0,y) =- \frac{5}{2\pi} y \neq 0$. This shows that $K_0(\cdot, y)$ must change sign in a neighborhood of $0$. We infer that the Poisson kernel for the Dirichlet problem on the punctured disk is sign-changing.  

\end{document}